\documentclass{amsart}

\usepackage{graphicx}
\usepackage{amsmath,bm}
\usepackage{algorithm}
\usepackage{algorithmic}
\usepackage{float}
\usepackage{amssymb}
\usepackage{diagbox}
\usepackage{epsfig}
\usepackage{epstopdf}
\usepackage{mathptmx}
\usepackage{subfigure}
\usepackage{multirow}
\usepackage{tabularx,booktabs}

\usepackage{lscape}
\usepackage{amsthm}
\usepackage{changes}
\usepackage{soul}
\usepackage{caption}
\soulregister\cite7 
\soulregister\citep7 
\soulregister\citet7 
\soulregister\ref7 
\soulregister\pageref7 

\usepackage{amsopn}
\DeclareMathOperator{\diag}{diag}

\graphicspath{{Fig/}}
\newtheorem{remark}{Remark}
\numberwithin{remark}{section}
\newtheorem{proposition}{Proposition}
\numberwithin{proposition}{section}
\numberwithin{equation}{section}
\newtheorem{definition}{Definition}
\numberwithin{definition}{section}
\newtheorem{theorem}{Theorem}
\numberwithin{theorem}{section}
\newtheorem{assumption}{Assumption}
\numberwithin{assumption}{section}
\newtheorem{corollary}{Corollary}
\numberwithin{corollary}{section}
\newtheorem{lemma}{Lemma}
\numberwithin{lemma}{section}

\begin{document}

\title[A MH-MLS]{A multilevel Hermite-type moving least squares method and its error bound}


\author{Sanpeng Zheng}
\address{(Sanpeng Zheng)School of Mathematical Sciences, Guizhou Normal University, Guiyang 550025, China}
\email{zhengsanpeng@gznu.edu.cn}
\thanks{The research of the first author was supported by Guizhou Provincial Education Department (Qianjiaoji[2024]57) and Guizhou Normal University (11904/0524102). Special thanks go to Prof. Wenwu Gao (Anhui Univ.) for his helpful discussions and suggestions.}

\author{Renzhong Feng}
\address{(Renzhong Feng)School of Mathematical Sciences \& Key Laboratory of Mathematics, Informatics and Behavioral Semantics, Ministry of Education, Beihang University, Beijing, China}
\email{fengrz@buaa.edu.cn}

\date{}


\begin{abstract}
The moving least squares method is a classical approach for scattered data fitting. In many applications, such as surface reconstruction, derivative values are also available to enhance accuracy and stability. However, a rigorous theoretical error analysis for the Hermite-type moving least squares method, which directly incorporates derivatives, has remained elusive. Consequently, applications often rely on numerical experimentation rather than theoretical guarantees. To provide a theoretically supported approach for solving such Hermite problems, we introduce a multilevel method that successively incorporates derivative data order-by-order, and propose a multilevel Hermite-type moving least squares method. By defining a specialized local polynomial reproduction, we derive the upper bounds for the approximation error at every level. The theoretical results not only provide guaranteed convergence orders but also enable the development of three computationally efficient variants of the method, which provide flexibility to balance accuracy, computational cost, and cases where derivatives of certain orders are unavailable. Numerical experiments confirm the effectiveness of the proposed methods and show that the observed convergence orders are consistent with theoretical predictions.
\end{abstract}

\maketitle


\section{Introduction}
\label{sec:1}
Data that exhibit no apparent distribution or underlying structures are referred to as scattered data. Advances in data acquisition and storage technologies continually generate such data in numerous fields. Handling such data with classical methods is often challenging, making the development of effective scattered data approximation methods an active research area \cite{Wendland2004}. Particularly, when these methods are applied to the numerical solution of partial differential equations (PDE), they become an important component of the well-known meshless (meshfree) method \cite{Fasshauer2007a,Fasshauer2015}.

The moving least squares (MLS) method, as one of the most classical approaches in scattered data fitting, can approximate the sampled function with high accuracy and continuity \cite{Levin1998,Mirzaei2015,Wendland2001a}. These advantages make MLS widely applicable to curve and surface fitting \cite{Amirfakhrian2016,Zhang2013}, numerical solution of PDEs \cite{Li2017}, and outlier detection \cite{Amir2018,Zheng2023}, and so on. Based on the MLS framework, Mirzaei et al. \cite{Mirzaei2016,Mirzaei2017,Mirzaei2011,Salehi2013} propose the generalized moving least squares (GMLS) method, which directly approximates a target functional using a set of observational functionals, and obtain some theoretical results.

In classical MLS, a set of sampled values of an unknown function $f$ on a scattered point set to approximate the function value at a certain point. However, in many applications, partial derivatives can also be utilized in addition to function values. For example, in the field of surface reconstruction \cite{Berger2016,Huang2024,Liu2012}, point cloud data are widely used, which contain the normals of the surface at each point. In particular, for the numerical solution of certain PDEs, some researchers \cite{Li2002,Li2003} point out that directly using the values of partial derivatives for modeling can yield better results.

The inclusion of derivatives turns MLS into Hermite-type moving least squares (H-MLS) method whose approximation result can be expressed as a Hermite-type quasi-interpolation. Currently, H-MLS plays an important role in numerous applications. In surface reconstruction, for instance, Li et al. \cite{Li2019a} propose a high-order reconstruction method from scattered data which are partially devoid of normals based on the flexibility of MLS. In the numerical solution of PDEs, the introduction of H-MLS into boundary-element methods by Li and Aluru \cite{Li2002,Li2003} stimulates a large amount of applications. The methods based on H-MLS offer great flexibility in the use of derivatives, yield quasi-interpolants that do not rely on an explicit mesh, and can deliver accurate numerical results. Therefore, H-MLS has gained considerable popularity in the analysis of solid materials over the past decade \cite{Hilali2021,Ma2022,Zhang2020a,Zhang2020,Zhao2023}. Some researchers believe that structures characterized by small, thin, or short features are especially well served by H-MLS. Beyond solid materials, in recent years, some researchers \cite{Rammane2024} point out while studying the solution of the Biharmonic Navier-Stokes equations that Hermite-type approximation is necessary. Therefore, they introduce H-MLS in such problems and obtain good results. These successes underscore the broad applicability and potential of H-MLS.

In H-MLS applications, the sampling point sets for function values and derivatives of various orders may differ. For instance, in surface reconstruction the peak of a cone carries no normal, and in the numerical solution of PDEs different derivatives may originate from the equations and boundary conditions. Therefore, H-MLS can be regarded as the generalization of the Hermite-Birkhoff problem \cite{Narcowich1994,Wu1992}, which means that the error estimates are challenging. In practice, researchers can usually only demonstrate the accuracy of the methods based on H-MLS through numerical experiments.

The study of approximation errors for H-MLS can be approached from two perspectives: the GMLS method and the Shepard method.

In the view of GMLS, H-MLS employs the point-evaluation functionals and derivative-evaluation functionals to approximate the given point-evaluation functional. Although GMLS provides a flexible framework that allows any desired functional to be approximated computationally by an arbitrary set of observational functionals, the existing theoretical results cover only the approximation of a derivative-evaluation functional by point-evaluation functionals \cite{Mirzaei2011,Mirzaei2016,Mirzaei2017}. Consequently, the current GMLS theory cannot be applied directly to the error analysis of H-MLS.

The Shepard method can be regarded as MLS using the polynomial space of degree zero. To solve the Hermite problem, Farwig \cite{Farwig1986} replaces the function value terms with the Taylor expansions at the corresponding points in the quasi-interpolation formulation of the Shepard method and proposes the error bound, which may be the earliest study on the error of H-MLS. Because of the use of the Taylor expansion, the sampling point sets for function values and for derivatives of all orders must be the same in Farwig's method. Meanwhile, the error order of Farwig's method highly depends on the order of the used derivatives. These are inconsistent with the cases encountered in current applications of H-MLS. Several authors \cite{Costabile2012,DA2016,DA2020} try to modify the use of Taylor expansions, yet neither issue can be fully resolved.

In classical H-MLS, the derivative residual terms are typically added directly into the optimization problem of MLS, which, in practice, obscures the properties of the shape functions in the quasi-interpolation formulation of H-MLS and makes it difficult to derive meaningful error bounds. Therefore, we adopt the idea of the multilevel method \cite{Crivellaro2017,Ohtake2005,Wendland2004} that applies derivative data order-by-order, and propose the optimization problems at each update in the view of GMLS, leading to the multilevel Hermite-type moving least squares (MH-MLS) method. The multilevel method decomposes the computation of shape functions into multiple subproblems, thereby facilitating the analysis of shape functions associated with derivatives of various orders and enabling the derivation of error estimates order-by-order. By defining a specialized local polynomial reproduction, we analyze the properties of the functions and derive rigorous error bounds for the approximation generated at every level. Guided by these theoretical results, we further propose two efficient updating strategies, the Shepard update which can update function explicitly and significantly reduces computation, and the skipping update which can ignore the derivatives of certain orders. These strategies lead to three variants of MH-MLS the multilevel Hermite-Type Shepard (MH-Shepard), the multilevel Hermite-Type Semi-Shepard (MH-Semi-Shepard) and the skipping-level Hermite-Type moving least squares (SH-MLS). In numerical experiments, MH-MLS and its three variants approximate the sampled function with high accuracy, and the convergence orders observed for the four methods at each level agree with the theoretical approximation orders.

The remainder of this paper is organized as follows. Section 2 introduces the optimization problems, symbols, and theoretical results related to MLS, GMLS, and classical H-MLS as preliminaries that are used in this paper. Section 3 details the construction of MH-MLS together with the accompanying theoretical results, and provides the explicit formulas for the Shepard and skipping updates. Section 4 reports numerical experiments that illustrate the approximation performance and individual features of the proposed MH-MLS and its three variants, and verify whether the observed convergence orders at each level are in accordance with the theoretical error orders. Section 5 concludes the paper.

\section{Preliminaries on moving least squares method}
\label{sec:2}

\subsection{Moving least squares method} 
\label{sec:2.1}
The moving least squares (MLS) method is generally attributed to Lancaster and Salkauskas \cite{Lancaster1981} based on the Shepard \cite{Shepard1968} method and McLain \cite{McLain1974} method, which can be described in the following way.

Let $f:\Omega\to\mathbb{R}$ be an unknown function, where $\Omega\subset\mathbb{R}^d$ is bounded and nonempty. Let $X=\{\bm{x}_i\}_{i=1}^N$ be a set of $N$ distinct points in $\Omega$ with corresponding sampled values $F=\{f(\bm{x}_i)\}^N_{i=1}$. Then $\forall \bm{x} \in \Omega$, the classical MLS approximation $s_{f,X}(\bm{x})=p^*(\bm{x})$. Here, $p^*$ is the solution to the following optimization problem 
\begin{equation}
	\label{P1-MLS}
	\min \limits_{p \in \mathbb{P}^d_m} \sum_{i=1}^{N}{\left(f(\bm{x}_i)-p(\bm{x}_i)\right)^2 \theta(\bm{x},\bm{x}_i) },
\end{equation}
where $\mathbb{P}^d_m$ is the space of $d$-variate polynomials of degree at most $m$ defined on $\mathbb{R}^d$, and $\theta(\cdot,\cdot)$ is a given weight function.

\begin{remark}
	\label{Remk:Weightfunction}
	Compactly supported weight functions are preferred for both theoretical and computational reasons. Therefore, in this paper, we set $\theta(\bm{x},\bm{y})=\Phi_{r}(\bm{x}-\bm{y})=\phi((\bm{x}-\bm{y})/r)$, where $\phi$ is a univariate and nonnegative function and supported in $[0,1]$ and positive in $[0,1/2]$. Further, for any given $r$ and $i$, let $\omega_i(\bm{x})=\Phi((\bm{x}-\bm{x}_i)/r)$.
\end{remark}

Levin \cite{Levin1998} and Wendland \cite{Wendland2001a} employs different approaches to establish error estimates for $s_{f,X}$ approximating $f$, both relying on the polynomial reproduction property of MLS. Since the theoretical development in this paper builds largely upon Wendland's framework, we recall the requisite preliminaries here. The fill distance of the point set $X$ in the domain $\Omega$ of $f$ is defined as $h_{X,\Omega}:=\sup\limits_{\bm{x}\in\Omega}{\min\limits_{1\leq i\leq N}{\|\bm{x}-\bm{x}_i\|_2}}$.

\begin{definition}
	\label{def:LPR}
	A process that defines for every set $X=\{\bm{x}_i\}_{i=1}^N \subseteq \Omega$, a family of functions $u_i=u_i^{X}:\Omega \to \mathbb{R},\ 1\leq i\leq N$, provides a local polynomial reproduction of degree $m$ on $\Omega$ if there exist constants $h_0,\ C_1,\ C_2\ >0$ such that 
	\begin{itemize}
		\item [(1)] $\sum_{i=1}^{N} {p(\bm{x}_i)u_i(\bm{x})}=p(\bm{x})$ for all $p\in \mathbb{P}^d_m$ and $\bm{x}\in\Omega$, 
		\item [(2)] $\sum_{i=1}^{N}{|u_i(\bm{x})|}\leq C_1$ for all $\bm{x}\in\Omega$,
		\item [(3)] for all $1\leq i\leq N$, $u_i(\bm{x})=0$, if $\|\bm{x}-\bm{x}_i\|_2>C_2 h_{X,\Omega}$,
	\end{itemize}
	are satisfied for all $X$ with $h_{X,\Omega}\leq h_0$.
\end{definition}
Whenever no confusion arises, we would simply refer to $\{u_i\}_{i=1}^N$ as an $m$-LPR. The following result follows from the multivariate Taylor expansion.

\begin{lemma}
	\label{lemma:LPR}
	Suppose that $\Omega\subseteq\mathbb{R}^d$ is bounded. Define $s=\sum_{i=1}^{N}f(\bm{x}_i)u_i$, where $\{u_i\}_{i=1}^N$ is an $m$-LPR. If $f\in C^{m+1}(\Omega^*)$, where $\Omega^*$ is the closure of $\bigcup_{\bm{x}\in\Omega} B(\bm{x},C_2h_0)$, then there exists a constant $C$ such that
	$$\|f-s \|_{L_{\infty}(\Omega)}\leq C h^{m+1}_{X,\Omega}|f|_{C^{m+1}(\Omega^*)},$$
	where $|f|_{C^{m+1}(\Omega^*)}:=\max_{|\bm{\alpha}|=m+1}\|D^{\alpha}f\|_{L_{\infty}(\Omega^*)}$ is a semi-norm.
\end{lemma}
The lemma can be covered by Theorem \ref{theorem:(m,l)-LPR} established later in this paper, hence its proof is omitted here. To prove that the MLS approximation can provide a local polynomial reproduction, we must ensure the existence and uniqueness of the solution to problem (\ref{P1-MLS}). Therefore, we introduce the definition of a unisolvent point set.

\begin{definition}
	\label{def:Unisolvent}
	For a given set $X=\{\bm{x}_i\}_{i=1}^N$ with $N\geq Q$, if the zero polynomial is the only polynomial from $\mathbb{P}^d_m$ that vanishes on all of them, then the set $X$ is called $\mathbb{P}^d_m$-unisolvent.
\end{definition}

\begin{remark}
	\label{Remk:Unisolvent}
	In this paper, Definition \ref{def:Unisolvent} can be extended to a set of functionals $\Lambda=\{\lambda_i\}_{i=1}^N$ and a linear function space $V$. Naturally, we say that $\Lambda$ is $V$-unisolvent if the zero-element is the only element in $V$ that vanishes on all functionals in $\Lambda$.
\end{remark}

For any $\bm{x}\in\Omega$, defining $I(\bm{x}):=\{i\in\{1,\cdots,N\}:\|\bm{x}-\bm{x}_i\|_2\leq r\}$ with $r$ being the support radius of the weight function in problem (\ref{P1-MLS}). The solution to problem (\ref{P1-MLS}) exists and is unique provided that the point set $\{\bm{x}_i:i\in I(\bm{x})\}$ is $\mathbb{P}^d_m$-unisolvent. In this setting, the following theorem presents an equivalent formulation of problem (\ref{P1-MLS}).

\begin{lemma}
	\label{lemma:equOnMLS}
	Suppose that for every $\bm{x}\in\Omega$ the set $\{\bm{x}_i:i\in I(\bm{x})\}$ is $\mathbb{P}^d_m$-unisolvent. Then the MLS approximation $s_{f,X}(\bm{x})=p^*(\bm{x})$ can be represented as
	\begin{equation}
		\label{equ:MLS-QI}
		s_{f,X}(\bm{x})=\sum^N_{i=1}{a^*_i(\bm{x}) f(\bm{x}_i)},
	\end{equation}
	where the coefficients $a^*_i(\bm{x})$ are determined by minimizing the quadratic optimization problem
	\begin{equation}
		\label{P2-MLS}
		\begin{split}
			\min_{\bm{a}(\bm{x})\in\mathbb{R}^N} &\quad \sum^N_{i=1}{a_i(\bm{x})^2 \frac{1}{\omega_i(\bm{x})}}\\
			\text{subject\ to}:&\quad \sum^N_{i=1} {a_i(\bm{x})p(\bm{x}_i)}=p(\bm{x}),\quad\forall p\in\mathbb{P}^d_m.
		\end{split}
	\end{equation}
\end{lemma}
Note that since the support of $\omega_i(\bm{x})$ is $B(\bm{x},r)$, the term $\frac{1}{\omega_i(\bm{x})}$ in problem (\ref{P2-MLS}) is undefined for indices $i$ where $\omega_i(\bm{x})=0$. For such $i$, one may simply set $a^*_i(\bm{x})=0$, thereby replacing the summation $\sum_{i=1}^N$ with $\sum_{i\in I(\bm{x})}$. Under these assumptions, the unique solution can be expressed explicitly, which completes the proof. As the proof is straightforward but requires a substantial amount of notation, we omit it here, and interested readers can refer to the proof of Theorem 4.3 in \cite{Wendland2004}. Let $\{p_i(\bm{x})\}_{i=1}^Q$ be any basis of $\mathbb{P}^d_m$, where $Q=\binom{m+d}{d}$. Then for any $\bm{x}\in\Omega$, if the two problems are well-posed, the solutions can be given respectively by
\begin{equation*}
	\label{equ:c_MLS}
	\bm{c}^*(\bm{x})=(\bm{P}^T\bm{W}(\bm{x})\bm{P})^{-1}\bm{P}^T\bm{W}(\bm{x})\bm{F},
\end{equation*}
\begin{equation}
	\label{equ:a_MLS}
	\bm{a}^*(\bm{x})=\bm{W}(\bm{x})\bm{P}(\bm{P}^T\bm{W}(\bm{x})\bm{P})^{-1}\bm{p}(\bm{x}),
\end{equation}
where $\bm{c}^*(\bm{x})$ denotes the coefficient vector of the solution $p^*(\bm{x})$ to problem (\ref{P1-MLS}),
\begin{align*}
	\bm{P}=\left(\begin{matrix}
		p_1(\bm{x}_1) & \cdots & p_Q(\bm{x}_1)\\
		\vdots& \ddots &\vdots\\
		p_1(\bm{x}_N) & \cdots & p_Q(\bm{x}_N)
	\end{matrix}
	\right),
	\bm{W}=\left(\begin{matrix}
		\omega_1(\bm{x}) & 0& \cdots & 0\\
		0&\omega_2(\bm{x})& \cdots & 0\\
		\vdots&\vdots&\ddots& \vdots\\
		0 &0& \cdots & \omega_N(\bm{x})
	\end{matrix}
	\right),
\end{align*}
$\bm{F}=(f(\bm{x}_1),\cdots,f(\bm{x}_N))^\top$, and $\bm{p}(\bm{x})=(p_1(\bm{x}),\cdots,p_Q(\bm{x}))^\top$.

\begin{remark}
	\label{Remk:MLS-QI}
	According to Lemma \ref{lemma:equOnMLS}, the MLS approximation can be represented as (\ref{equ:MLS-QI}), known as the quasi-interpolation formulation of MLS, in which $a^*_i(\bm{x})$ is termed the $i$-th shape function. The formulation decouples the sampled values from the point $\bm{x}$. It is readily seen that the resulting $\bm{a}^*(\bm{x})$ is independent of the selection of bases for $\mathbb{P}^d_m$.
\end{remark}

The assumption in Lemma \ref{lemma:equOnMLS} that ``$\{\bm{x}_i:i\in I(\bm{x})\}$ is $\mathbb{P}^d_m$-unisolvent'' not only ensure the equivalence of problems (\ref{P1-MLS}) to (\ref{P2-MLS}), but also guarantee the unique solvability of the MLS problem. Therefore, when proving the error bound of MLS, Wendland proposes the following important proposition.

\begin{proposition}
	\label{Prop:monh}
	Let $\Omega\subseteq\mathbb{R}^d$ be compact and satisfy an interior cone condition with angle $\theta\in(0,\pi/2)$ and radius $r_c$. For a given $m\in\mathbb{N}^+$, define $C_{\theta,m}:=\frac{16(1+\sin\theta)^2m^2}{3\sin^2\theta}$ and let
	\begin{equation}
		\label{equ:h_MLS}
		h_{\theta,m,r_c}=\frac{r_c}{C_{\theta,m}}.
	\end{equation}
	For any $X \subseteq \Omega$ with $h_{X,\Omega}\leq h_{\theta,m,r_c}$ and any $\bm{x}\in\Omega$, the set $X\cap B(\bm{x},C_{\theta,m}h_{X,\Omega})$ is $\mathbb{P}^d_m$-unisolvent. Consequently, $X$ is also $\mathbb{P}^d_m$-unisolvent.
\end{proposition}

Since the remainder of this paper does not rely on properties of the interior cone condition, we omit its definition. After having Proposition \ref{Prop:monh} as the theoretical guarantee, under the assumption of the scattered point set being quasi-uniform, Wendland proves the properties of the shape functions in the MLS.

\begin{definition}
	\label{def:Quasi-uniform}
	The separation distance of $X$ is defined by $q_X:=\frac{1}{2}\min_{i\neq j}{\|\bm{x}_i-\bm{x}_j\|_2 }$.
	A set $X$ of data sites is said to be quasi-uniform with respect to a constant $c_{qu}>0$ if $q_X\leq h_{X,\Omega}\leq c_{qu}q_X$.
\end{definition}

\begin{lemma}
	\label{lemma:LPROfMLS}
	Suppose that $\Omega\subseteq\mathbb{R}^d$ is compact and satisfies an interior cone condition with angle $\theta\in(0,\ \pi/2)$ and radius $r_c$. Fix $m\in\mathbb{N}^+$, there exists constant $C_{\theta,m}$ and $h_{\theta,m,r_c}$	that can be calculated exactly. For any quasi-uniform $X \subseteq \Omega$ with $h_{X,\Omega}\leq h_{\theta,m,r_c}$, set the support radius in MLS as $r=2C_{\theta,m}h_{X,\Omega}$, then for all $f\in C^{m+1}(\Omega^*)$, problem (\ref{P2-MLS}) is uniquely solvable, and $\{a_i^*(\bm{x})\}^N_{i=1}$ is an $m$-LPR.
\end{lemma}

As the proof of Proposition \ref{Prop:monh} and Lemma \ref{lemma:LPROfMLS} are lengthy, we refrain from repeating Wendland's analysis here, and interested readers can refer to Chapters 3 and 4 of the book \cite{Wendland2004}. Combining Lemmas \ref{lemma:LPR} and \ref{lemma:LPROfMLS}, we conclude that MLS based on $\mathbb{P}^d_m$ achieves approximation order $m+1$.

In Wendland's analysis, the case of $m = 0$ is not contained, which would make the denominator of (\ref{equ:h_MLS}) equal to zero. This is because that MLS based on $\mathbb{P}^d_0$ can be regarded as the classic Shepard method, and the relevant error bound is proposed in \cite{Farwig1986}. 

Through simple analysis and modification, we can ensure that Proposition \ref{Prop:monh} and Lemma \ref{lemma:LPROfMLS} remain valid when $m = 0$.	Because all functions in $\mathbb{P}^d_0$ are constant functions, according to Definition \ref{def:Unisolvent}, the nonempty $X\cap B(\bm{x},Ch_{X,\Omega})$ must be $\mathbb{P}^d_0$-unisolvent. Then, according to the definition of the fill distance, we set $C_{\theta,0}=1.5$, $h_{\theta,0,r_c}=+\infty$ and define $C_{\theta,0}h_{\theta,0,r_c}:=r_c$, which suffices to cover the case $m=0$ for Proposition \ref{Prop:monh} and Lemma \ref{lemma:LPROfMLS}. The choice of $C_{\theta,0}\ge 1$ does not affect the analysis in this paper. In this case, the shape functions are
\begin{equation}
	\label{equ:ShepardShapeFunctions}
	a^*_{i}(\bm{x})=\frac{\omega_{i}(\bm{x})}{\sum_{j=1}^{N}\omega_{j}(\bm{x})},
\end{equation}
which form a $0$-LPR, obviously.

\begin{remark}
	\label{Remk:m}
	After adding the values of $C_{\theta,0}$ and $h_{\theta,0,r_c}$, it can be observed that as long as the domain $\Omega$ satisfies the cone condition, the sequence $\{h_{\theta,m,r}\}^{+\infty}_{m=0}$ is monotonically decreasing with respect to $m$. This implies that for any point set $X$  with fill distance $h_{X,\Omega}$, there always exists an $m$ such that the MLS problem is uniquely solvable at every $\bm{x}\in\Omega$ with $r=2C_{\theta,m}h_{X,\Omega}$ as the weight function support radius and based on $\mathbb{P}^d_m$. In other words, in practice, for almost all cases of singular problems in MLS can be avoided by reducing $m$ or increasing $r$.
\end{remark}

\subsection{Generalized moving least squares method}

After introducing the important theoretical framework related to MLS, we introduce the generalized moving least squares (GMLS) method and view this approximation problem from the functional perspective. In a GMLS problem, assume $f$ lies in a certain function space $\mathcal{F}$ and its values under a set of bounded linear functionals $\{\lambda_i\}_{i=1}^N$ are known, the aim is to approximate the action of a target functional $\lambda$ on $f$. The approximation $\tilde{\lambda}(f)$ is defined as $\lambda(p^*)$, where $p^*$ denotes the solution to the following optimization problem.
\begin{equation}
	\label{P1-GMLS}
	\min \limits_{p \in \mathcal{P}} \sum_{i=1}^{N}{\left(\lambda_i(f)-\lambda_i(p)\right)^2 \tilde{\theta}(\lambda,\lambda_i) }.
\end{equation}

If $\{\lambda_i\}^N_{i=1}$ and $\lambda$ all are the point-evaluation functional, i.e., $\lambda_i=\delta_{\bm{x}_i},\ 1\leq i\leq N,\ \lambda=\delta_{\bm{x}}$, $\tilde{\theta}(\delta_{\bm{x}},\delta_{\bm{x}_i})=\Phi((\bm{x}-\bm{x}_i)/\delta)$ and set $\mathcal{P}=\mathbb{P}^d_m$, then problem (\ref{P1-GMLS}) would become problem (\ref{P1-MLS}). By applying a similar idea to MLS, an equivalent problem to (\ref{P1-GMLS}) can be obtained.

\begin{lemma}
	\label{lemma:equOnGMLS}
	Suppose that $\Lambda=\{\lambda_1\cdots,\lambda_N\}$ is $\mathcal{P}$-unisolvent. Then problem (\ref{P1-GMLS}) is uniquely solvable and the solution $\tilde{\lambda}(f)=\lambda(p^*)$ can be represented as
	\begin{equation*}
		\tilde{\lambda}(f)=\sum_{i=1}^{N}{a^*_i(\lambda)\lambda_i(f)},
	\end{equation*}
	where the coefficients $a^*_i(\lambda)$ are determined by minimizing the quadratic optimization problem
	\begin{equation}
		\label{P2-GMLS}
		\begin{split}
			\min_{\bm{a}\in\mathbb{R}^N} &\quad \sum_{i=1}^{N}{a_i^2 \frac{1}{\tilde{\theta}(\lambda,\lambda_i)}}				\\
			\text{subject\ to}:&\quad \sum_{i=1}^{N} {a_i\lambda_i(p)}=\lambda(p),\quad\forall p\in\mathcal{P}.
		\end{split}
	\end{equation}
\end{lemma}

By introducing a specialized local polynomial reproduction property, Mirzaei et al. \cite{Mirzaei2011,Mirzaei2017} derive error bounds for approximating the derivative-evaluation functional $\delta_{\bm{x}}D^{\bm{\alpha}}$ by point-evaluation functionals $\{\delta_{\bm{x}_i}\}_{i=1}^N$, where $\bm{\alpha}$ denotes a $d$-dimensional multi-index. As mentioned in Introduction, the Hermite-type moving least squares is a GMLS but there are currently no relevant error estimates.

Problems (\ref{P1-GMLS}) and (\ref{P2-GMLS}) propose a flexible framework that computationally permits the use of an arbitrary set of functionals $\{\lambda_i\}_{i=1}^N$ to approximate a target functional $\lambda$. Although it cannot provide much theoretical support, this view is very beneficial in the subsequent analysis.

\subsection{The classical Hermite-type moving least squares method}
\label{sec:2.3}
For an unknown function $f:\Omega\to\mathbb{R}$ with $\Omega\subset\mathbb{R}^d$, let $F_k:=\bigcup_{|\bm{\alpha}|=k}\{D^{\bm{\alpha}}f(\bm{x}_{k,i})\}_{i=1}^{N_k}$ denote the $k$-th order sampling values of $f$, and $X_{k}=\{\bm{x}_{k,i}\}_{i=1}^{N_{k}}\subset \Omega\subseteq \mathbb{R}^d$ is the corresponding sampling point set. Naturally, the function value sampling $F_0:=\{f(\bm{x}_{0,i})\}_{i=1}^{N_0}$ is the $0$-th order sampling, and $X_0=\{\bm{x}_{0,i}\}_{i=1}^{N_0}$. Suppose that sampling data up to $L$-th order and the corresponding point sets are available, and for any $k$, the fill distance of $X_{k}$ is $h_k$.

For notational simplicity, we partition and order the multi-indices $\bm{\alpha}$. For any $k$, the number of multi-indices satisfying $|\bm{\alpha}|=k$ is $Q_k=\binom{k+d-1}{k}$, and we enumerate them as $\{\bm{\alpha}_{k,j}\}_{j=1}^{Q_k}$. Accordingly, the differential operator $D^{\bm{\alpha}_{k,j}}$ is abbreviated as $D_{k,j}$. Similarly, the point-evaluation functional $\delta_{\bm{x}_{k,i}}$ is denoted by $\delta_{k,i}$.

In numerous applications of the classical Hermite-type moving least squares (H-MLS), researchers obtain the approximation value or function by solving the following optimization problem.
\begin{equation}
	\label{P1-MI-MLS}
	\resizebox{\textwidth}{!}{$
		\min \limits_{p \in \mathbb{P}^d_m} \sum_{i=1}^{N}{\left(f(\bm{x}_{0,i})-p(\bm{x}_{0,i})\right)^2 \omega_{0,i}(\bm{x})} + \sum_{k=1}^{L}{ \left(\kappa_k \sum^{Q_k}_{j=1}{\left( \sum_{i=1}^{N_k}  {\left(D_{k,j}f(\bm{x}_{k,i})-D_{k,j}p(\bm{x}_{k,i})\right)^2} \omega_{k,i}(\bm{x})  \right) } \right)  },$}
\end{equation}	
where $\{\omega_{k,i}(\bm{x})\}^L_{k=0}$ are the weight functions defined as Remark \ref{Remk:Weightfunction}, and they can be generated by different univariate functions $\{\phi_k\}^L_{k=0}$. Here, the parameters $\{\kappa_k\}_{k=1}^L$ are the so-called penalty parameters. The larger $\kappa_k$, the more closely the approximation fits the $k$-th order sampling. Obviously, the effect of adjusting these parameters can be achieved by modifying the corresponding $\phi_k$, so we drop the penalty parameters in subsequent formulations.

\begin{remark}
	\label{Remk:H-MLS}
	Some scholars believe that one of the motivations for H-MLS is to enhance the stability. This is because the terms following the plus sign in problem (\ref{P1-MI-MLS}) can be regarded as penalty (or regularization) terms, which can transform a singular (or nearly singular) MLS problem into one with a unique solution. According to Remark \ref{Remk:m}, theoretically, the original MLS problem has a unique solution with a smaller $m_0$. Therefore, the addition of derivative information can be regarded as increasing the degree of the polynomial space from $m_0$ to $m$, which intuitively improves the accuracy of the approximation. Therefore, it can be concluded that in most cases, claiming that H-MLS improves accuracy is equivalent to claiming that H-MLS enhances stability.
\end{remark}

For any $0\le k\le L$ and $1\le j\le Q_k$, there is $\delta_{k,i}D_{k,j}(f)=D_{k,j}f(\bm{x}_{k,i})$. We define $\Lambda=\bigcup_{k=0}^L\bigcup_{j=1}^{Q_k}\{\delta_{k,i}D_{k,j}\}^{N_k}_{i=1}$, where $\delta_{0,i}D_{0,1}:=\delta_{0,i}$. Choosing $\mathcal{P}=\mathbb{P}^d_m$, it follows from Lemma \ref{lemma:equOnGMLS} that if $\Lambda$ is $\mathbb{P}^d_m$-unisolvent, the solution $\tilde{s}(\bm{x})=p^*(\bm{x})$ to problem (\ref{P1-MI-MLS}) can be expressed as
\begin{equation}
	\label{equ:MI-MLS-QI}
	\tilde{s}(\bm{x})=\sum^L_{k=0}{\sum^{Q_k}_{j=1}{\sum_{i=1}^{N_k}{\tilde{a}_{k,j,i}(\bm{x})D_{k,j}f(\bm{x}_{k,i})			
	}                }                },
\end{equation}
where the coefficients $\tilde{a}_{k,j,i}(\bm{x})$ are determined by minimizing the quadratic optimization problem
\begin{equation}
	\label{P2-MI-MLS}
	\begin{split}
		\min_{\forall 0\leq k\leq L, \forall 1\leq j\leq Q_k,\ \bm{a}_{k,j}\in \mathbb{R}^{N_k}} &\quad 	\sum_{i=1}^{N_0}{a^2_{0,1,i} \frac{1}{\omega_{0,i}(\bm{x})}} +\sum^L_{k=1}{\sum^{Q_k}_{j=1}{\sum_{i=1}^{N_k}{a^2_{k,j,i}\frac{1}{\omega_{k,i}(\bm{x})}			
		}                }                }\\	
		\text{subject\ to}:&\quad \sum^L_{k=0}{\sum^{Q_k}_{j=1}{\sum_{i=1}^{N_k}{a_{k,j,i}(\bm{x})D_{k,j}p(\bm{x}_{k,i})			
		}                }                }=p(\bm{x}),\quad\forall p\in\mathbb{P}^d_m.
	\end{split}
\end{equation}
Here, $\bm{a}_{k,j}=\left(a_{k,j,1},\cdots,a_{k,j,N_k}\right)^{\top}$. Similarly, we denote $\bm{a}_{k}=\left(\bm{a}^{\top}_{k,1},\cdots,\bm{a}^{\top}_{k,Q_k}\right)^{\top}$ and $\bm{a}=\left(\bm{a}^{\top}_{0},\cdots,\bm{a}^{\top}_{L}\right)^{\top}$ which are column vectors. Under the previous assumptions, for any given $\bm{x}$, problem (\ref{P2-MI-MLS}) is a strictly convex quadratic optimization problem in $\bm{a}$ with linear constraints, so its unique solution, which depends on $\bm{x}$, can be denoted by $\tilde{\bm{a}}(\bm{x})$.
\begin{remark}
	\label{Remk:Hermite-QI}
	The expression (\ref{equ:MI-MLS-QI}) is consistent with classical Hermite interpolation, so the method is termed Hermite-type MLS. In most applications, the expression (\ref{equ:MI-MLS-QI}) of H-MLS is the key. Due to its similarity to the Hermite interpolation, we refer to this form (\ref{equ:MI-MLS-QI}) as a Hermite-type quasi-interpolation (HQI) of $f$, which can be classified as a differential quasi-interpolation (DQI), although its form differs from the classical DQI \cite{Buhmann2022}.
\end{remark}

The extensive application of H-MLS demonstrates the value of HQI. For instance, some researchers \cite{Rammane2024} believe that the Hermite-type approximation is necessary in the solution to the Biharmonic Navier-Stokes equations. However, establishing general error estimates for HQI remains challenging. In many applications of H-MLS \cite{Hilali2021,Ma2022,Zhang2020a,Zhang2020,Zhao2023}, the approximation accuracy is still primarily demonstrated through numerical experiments. Or, using the analysis method based on Shepard's approach, it requires that $X_0 = X_1 = \cdots = X_L$ or that they have specific distributions \cite{Farwig1986,Costabile2012,DA2016,DA2020}.

\section{The multilevel Hermite-type moving least squares and its error bound}
\label{sec:3}
While the classical H-MLS is computationally feasible, its error analysis, as discussed in Section \ref{sec:2.3}, remains elusive. One of the crucial reasons is that in problem (\ref{P2-MI-MLS}), the shape functions of H-MLS are difficult to distinguish, but intuitively, their properties should be related to the order of the corresponding sampling. The success of H-MLS reveals a strong demand for the Hermite-type quasi-interpolation (HQI) in applications, which has motivated us to develop a method with theoretical error bounds that is convenient for analysis.

Therefore, we employ a multilevel approach, sequentially adding sampling data order-by-order to facilitate the analysis of the properties of the corresponding shape functions, thereby yielding error estimates for the approximations. Following this idea, we propose a multilevel H-MLS, and establish the corresponding theoretical analysis.

The use of the multilevel method is the key that unlocks our rigorous error analysis, providing guaranteed convergence orders for each level. Building on these results, we further propose two specialized updating strategies to address application needs, which demonstrates the value of the theoretical analysis and the excellent flexibility of the proposed method.
\subsection{Construction of the multilevel Hermite-type moving least squares method}
\label{sec:3.1}

In this paper, we assume that $X_0, X_1, \cdots, X_L$ are all quasi-uniform and the domain $\Omega\subseteq\mathbb{R}^d$ of $f$ is taken to be compact and to satisfy an interior cone condition with angle $\theta\in(0,\pi/2)$ and radius $r_c$, which are the general assumptions used in the MLS theoretical analysis. In order to facilitate the analysis of the limit process and the error bound, we assume that the fill distances of all sampling sets are equivalent, i.e. Assumption \ref{Assu:h} which ensures that at the limit process, all $\{X_k\}_{k=0}^L$ would fill $\Omega$ at an equivalent rate.
\begin{assumption}
	\label{Assu:h}
	There exists two constants $c_1$ and $c_2$, such that for every $0\le k\le L$, $c_1 h_k\leq h_0 \leq c_2 h_k$ holds.
\end{assumption}

According to Remark \ref{Remk:m}, we can find that only under the assumption that $\Omega$ satisfies an interior cone condition, for every $0\le k\le L$, there must exist $m_k \geq 0$ such that $X_k$ satisfies Proposition \ref{Prop:monh}, i.e. $X_k\cap B(\bm{x},C_{\theta,m_k}h_{k})$ is $\mathbb{P}^d_{m_k}$-unisolvent for any $\bm{x}\in \Omega$. For instance, even if a certain $X_l$ is very sparse, at least $m_l = 0$ can ensure that for any $\bm{x}\in \Omega$,  $X_l\cap B(\bm{x},C_{\theta,0}h_{l})$ is non-empty and $\mathbb{P}^d_{0}$-unisolvent.

\begin{remark}
	\label{Remk:mk}
	In the following discussion and multilevel method, $m_k$ can be any value that can ensure $X_k$ satisfies Proposition \ref{Prop:monh}. However, in our minds, considering that $m_k$ is the maximum value that can ensure $X_k$ satisfies Proposition \ref{Prop:monh} would be helpful for understanding the proposed method.
\end{remark}

In multilevel methods, the samples are not utilized all at once. Instead, at each level the computation is based only on a subset of the samples. The general process proceeds as follows:
\begin{itemize}
	\item Step $0$: obtain an approximation $s_0$ only by $X_0$ and the corresponding samples.
	\item Step $1$: modify $s_0$ to $s_1$ by $X_1$ and the corresponding samples.
	\item Steps $2$ to $L$: and so on until we reach $s_L$.
\end{itemize}

Based on the framework, in our method, we employ classical MLS to obtain $s^{(0)}_f(\bm{x})$ at Step $0$. Specifically, let the polynomial space in problem (\ref{P2-MLS}) be $\mathbb{P}^d_{m_0}$ and the support radius of the weight function be $r_0=2C_{\theta,m_0}h_0$. Based on Proposition \ref{Prop:monh}, problem (\ref{P2-MLS}) has a unique solution, $\bm{a}^*_{0}(\bm{x})$. Without confusion, let $\bm{a}^*_{0,1}(\bm{x})=\bm{a}^*_{0}(\bm{x}) = \left(\bm{a}^*_{0,1,1}(\bm{x}), \cdots, \bm{a}^*_{0,1,N_0}(\bm{x})\right)^{\top}$. Consequently, the approximation function obtained at this step is
\begin{equation*}
	s^{(0)}_f(\bm{x}):=\sum_{i=1}^{N_0}{a^*_{0,1,i}(\bm{x}) f(\bm{x}_{0,i})}.
\end{equation*}
Referring to equation (\ref{equ:a_MLS}), we obtain
\begin{equation*}
	\bm{a}^*_{0}(\bm{x})=\bm{W}_{0}(\bm{x})\bm{P}_{0}(\bm{P}_{0}^T\bm{W}_{0}(\bm{x})\bm{P}_{0})^{-1}\bm{p}_{0}(\bm{x}),
\end{equation*}
where the definitions of $\bm{W}_{0}(\bm{x}),\ \bm{P}_{0},\ \bm{p}_{0}(\bm{x})$ are as given previously.

At Step $l$ with $1 \leq l \leq L$, we adopt a key principle of multilevel method. The target of approximation is not $f$ but rather $f-s^{(l-1)}_f$. Suppose that $s^{(l-1)}_f$ obtained in Step $(l-1)$ is an HQI of the form \eqref{equ:MI-MLS-QI} with shape functions $\bigcup^{l-1}_{k=0}\bigcup^{Q_k}_{j=1}\{a^*_{k,j,i}\}_{i=1}^{N_{k}}$, i.e., $s^{(l-1)}_f(\bm{x})=\sum^{l-1}_{k=0}{\sum^{Q_k}_{j=1}{\sum_{i=1}^{N_k}{a^*_{k,j,i}(\bm{x})D_{k,j}f(\bm{x}_{k,i})			
}                }                }.$ To approximate $f-s^{(l-1)}_f$, we construct a specialized GMLS problem. 

We define a functional,
\begin{equation}
	\label{equa:R}
	R^{(l-1)}_{\bm{x}}:=\delta_{\bm{x}}-\sum^{l-1}_{k=0}{\sum^{Q_k}_{j=1}{\sum_{i=1}^{N_k}{a^*_{k,j,i}(\bm{x}) \delta_{k,i}D_{k,j}}}}.
\end{equation}
Clearly, $R^{(l-1)}_{\bm{x}}$ is linear, and for any function $f$, we have $R^{(l-1)}_{\bm{x}}(f)=f(\bm{x})-s_f^{(l-1)}(\bm{x})$. Let $T_{l}=span\ \{\bm{x}^{\bm{\alpha}_{k,j}}|l\leq k\leq m_{l}+l,\ 1\leq j\leq Q_{k}\}$. For notational simplicity, we denote $\tilde{m}_l=m_l+l$ for all $0\le l\le L$. Let $\mathcal{P}=T_{l}$ and $\Lambda_{l}=\bigcup^{Q_{l}}_{j=1}\{\delta_{l,i}D_{l,j}\}^{N_{l}}_{i=1}=\bigcup_{|\bm{\alpha}|= l}\{\delta_{l,i}D^{\bm{\alpha}}\}^{N_{l}}_{i=1}$. Then, according to the GMLS problem (\ref{P2-GMLS}), $R^{(l-1)}_{\bm{x}}$ can be approximated by a linear combination of functionals in $\Lambda_{l}$, with the combination coefficients depending on $\bm{x}$ denoted by $\bm{a}^*_{l}(\bm{x})$. The specific problem to be solved is
\begin{equation}
	\label{P-MH-MLS}
	\begin{split}
		\min_{\bm{a}_{l,1},\cdots,\bm{a}_{l,Q_l} \in\mathbb{R}^{N_l}} &\quad \sum^{Q_l}_{j=1}{\sum_{i=1}^{N_l}{a^2_{l,j,i} \frac{1}{\omega_{l,i}(\bm{x})}}} \\
		\text{subject to:}&\quad \sum^{Q_l}_{j=1}{\sum_{i=1}^{N_l}{a_{l,j,i}(\bm{x})D_{l,j}p(\bm{x}_{l,i})}} = R^{(l-1)}_{\bm{x}}(p) ,\ \forall p\in T_{l}.		
	\end{split}
\end{equation}

To present the solution of problem (\ref{P-MH-MLS}), we define some notation. As noted in Remark \ref{Remk:MLS-QI}, once $T_l$ is specified, the solution is independent of the particular basis employed for computation. We therefore let $\{p_i(\bm{x})\}_{i=1}^{\tilde{Q}_l}$ be a basis for $T_l$, where $\tilde{Q}_l=\binom{\tilde{m}_l+d}{d}-\binom{l-1+d}{d}$. Then naturally we denote $\bm{p}_{l}(\bm{x})=(p_1(\bm{x}),\cdots,p_{\tilde{Q}_l}(\bm{x}))^\top$.
For all $0\le k\le l$, define
\begin{equation*}
	\bm{P}_{k,l}=\left(	D_{k,1}\bm{p}_{l}(\bm{x}_{k,1}),
	\cdots,
	D_{k,1}\bm{p}_{l}(\bm{x}_{k,N_{k}}),
	\cdots,
	D_{k,Q_{k}}\bm{p}_{l}(\bm{x}_{k,1}),
	\cdots,
	D_{k,Q_{k}}\bm{p}_{l}(\bm{x}_{k,N_{k}})\right)^{\top}.
\end{equation*}
To simplify notation, we write $\bm{P}_{l}=\bm{P}_{l,l}$ and define the vector function
\begin{align*}
	\label{equ:Rp}
	\bm{R}_{p}(\bm{x}):=
	\begin{pmatrix}
		R^{(l-1)}_{\bm{x}}(p_1)\\
		\vdots\\
		R^{(l-1)}_{\bm{x}}(p_{\tilde{Q}_l})
	\end{pmatrix}
	=\bm{p}_{l}(\bm{x})-\sum_{k=0}^{l-1} {\bm{P}^{\top}_{k,l}  \bm{a}^*_{k} }.
\end{align*}
Let $\bm{W}_l=\diag \left( {\omega_{l,1}(\bm{x})},\cdots,{\omega_{l,N_l}(\bm{x})}\right)$, then the matrix $\tilde{\bm{W}}_l$ consists of $Q_l$ diagonal blocks, each being $\bm{W}_l$. With these notations established, we can state the following result.
\begin{theorem}
	\label{theorem:S-MH-k+1}
	Suppose that in problem (\ref{P-MH-MLS}), for all $i$, the weight functions $\omega_{l,i}(\bm{x})$ are generated from the same univariate function $\phi_{l}$ described in Remark \ref{Remk:Weightfunction}, with support radius $r_{l}=2C_{\theta,m_{l}}h_{l}$. Then for any $\bm{x}\in\Omega$, the problem has a unique solution $\bm{a}^*_{l}$, and
	\begin{equation*}
		\bm{a}^*_{l}=\tilde{\bm{W}}_{l}\bm{P}_{l}\left(\bm{P}_{l}^T\tilde{\bm{W}}_{l}\bm{P}_{l}\right)^{-1}\bm{R}_{p}(\bm{x}).
	\end{equation*}
\end{theorem}
\begin{proof}
	For any $\bm{x}\in \Omega$, define $I(\bm{x}):=\{ i\in \{1\cdots,N_l\}:\bm{x}_{l,i}\in B(\bm{x}, r_{l})\}$ and $\tilde{I}(\bm{x}):=\{ i\in \{1\cdots,N_l\}:\bm{x}_{l,i}\in B(\bm{x}, r_{l}/2)\}$ .
	Then for any $\bm{c}\in \mathbb{R}^{\tilde{Q}_l}\setminus \{\bm{0}\}$, let $\tilde{p}(\bm{x})=\bm{p}^{\top}_{l}(\bm{x})\bm{c}\in T_{l}$. We obtain
	\begin{align*}
		\bm{c}^{\top} \bm{P}_{l}^T\tilde{\bm{W}}_{l}\bm{P}_{l}\bm{c}&=\sum^{Q_l}_{j=1} { \sum^{N_l}_{i=1}{\omega_{l,i}(\bm{x}) \left( D_{l,j}\tilde{p}(\bm{x}_{l,i})\right)^2    } }\\
		&=\sum^{Q_l}_{j=1} { \sum_{i\in I(\bm{x})}{\omega_{l,i}(\bm{x}) \left( D_{l,j}\tilde{p}(\bm{x}_{l,i})\right)^2    } }\\
		&\geq \sum^{Q_l}_{j=1} { \sum_{i\in \tilde{I}(\bm{x})}{\omega_{l,i}(\bm{x}) \left( D_{l,j}\tilde{p}(\bm{x}_{l,i})\right)^2    } }.
	\end{align*}
	Since $\tilde{p}(\bm{x})\in T_{l}\subset \mathbb{P}^d_{\tilde{m}_{l}}$, there exists $j$ such that $D_{l,j} \tilde{p}(\bm{x}) \in \mathbb{P}^d_{m_{l}}$ and $D_{l,j} \tilde{p}(\bm{x})\neq 0$. Because $m_l$ enables $X_l$ to satisfy Proposition \ref{Prop:monh}, the set $X_{l}\cap B(\bm{x},r_{l}/2)$ is $\mathbb{P}^d_{m_{l}}$-unisolvent, which means that $\{D_{l,j} \tilde{p}(\bm{x}_{l,i}): i\in \tilde{I}(\bm{x})\}$ are not all zero. Therefore we have $\bm{c}^{\top} \bm{P}_{l}^T\tilde{\bm{W}}_{l}\bm{P}_{l}\bm{c}>0$. By the arbitrariness of $\bm{c}$, it follows that $\bm{P}_{l}^T\tilde{\bm{W}}_{l}\bm{P}_{l}$ is strictly positive definite, and consequently invertible.
	
	Next, simply replace the quantities in problem (\ref{P2-GMLS}) with those in problem (\ref{P-MH-MLS}) to obtain the result of this theorem. The details can be found in the results of Section 3 in \cite{Mirzaei2011}.
\end{proof}

Because of the existence and uniqueness of the solution to problem  (\ref{P-MH-MLS}), we can always approximate the error functional $R^{(l-1)}_{\bm{x}}$ by $\sum^{Q_{l}}_{j=1}{\sum_{i=1}^{N_{l}}{a^*_{l,j,i}(\bm{x})D_{l,j} } } $. Consequently, at Step $l$ we can obtain the approximating function

\begin{equation*}
	s^{(l)}_f(\bm{x}):=s^{(l-1)}_f(\bm{x})+	\sum^{Q_{l}}_{j=1}{\sum_{i=1}^{N_{l}}{a^*_{l,j,i}(\bm{x})D_{l,j}f(\bm{x}_{l,i}) } }                =
	\sum^{l}_{k=0}{\sum^{Q_k}_{j=1}{\sum_{i=1}^{N_k}{a^*_{k,j,i}(\bm{x})D_{k,j}f(\bm{x}_{k,i}) } }                }.
\end{equation*}

Since $s^{(0)}_f(\bm{x})$ can be viewed as an HQI with $l=0$, by repeatedly solving problem (\ref{P-MH-MLS}) we can update $s^{(0)}_f(\bm{x})$ to $s^{(L)}_f(\bm{x})$ according to Theorem \ref{theorem:S-MH-k+1}. This is precisely the multilevel Hermite-type moving least squares (MH-MLS) method proposed in this paper. In this work, the strategy of solving problem (\ref{P-MH-MLS}) to update $s^{(l)}_f$ is referred to as the \textbf{standard update}.

Notably, MH-MLS is an HQI, so when computing the shape functions $\bm{a}^*_{l}(\bm{x})$ at each step, it can be found from the computational formulas that the corresponding sampled values $F_{l}$ are actually not required, which means that the computation of MH-MLS is independent of the function $f$. The whole process of MH-MLS is shown in Algorithm \ref{Alg:1}.
\begin{algorithm}
	\caption{The multilevel Hermite-type moving least squares method}
	\raggedright
	\label{Alg:1}
	{\bf Input:} Sampling point sets $\{X_l\}^{L}_{l=0}$, corresponding sampled values $\{\bm{F}_l\}^{L}_{l=0}$,  $\{m_l\}^{L}_{l=0}$, support radii $\{r_l\}^{L}_{l=0}$, evaluation point $\bm{x}$;
	\begin{algorithmic}
		\STATE Generate a basis $\{p_i(\bm{x})\}_{i=1}^{\tilde{Q}_0}$ for $\mathbb{P}^d_{m_0}$, where $\tilde{Q}_0=\binom{m_0+d}{d}$;
		\STATE Compute matrices $\bm{W}_{0}(\bm{x})$, $\bm{P}_0$ and vector $\bm{p}_0(\bm{x})$ (see problem (\ref{P1-MLS}));
		\STATE $\bm{a}^*_{0}(\bm{x})=\bm{W}_{0}(\bm{x})\bm{P}_{0}(\bm{P}_{0}^T\bm{W}_{0}(\bm{x})\bm{P}_{0})^{-1}\bm{p}_{0}(\bm{x})$;
		\STATE $s^{(0)}(\bm{x})=\bm{F}_{0}^{\top}\bm{a}^*_{0}(\bm{x})$;
		\FOR{$l=1,\ \cdots,\ L$ }
		\STATE{$\tilde{m}_l=m_l+l$;}
		\STATE Generate a basis $\{p_i(\bm{x})\}^{\tilde{Q}_l}_{i=1}$ for $T_{l}=span\ \{\bm{x}^{\bm{\alpha}_{k,j}}|l\leq k\leq \tilde{m}_l,\ 1\leq j\leq Q_k\}$ and the multi-index set $\{\bm{\alpha}_{l,j}:1\leq j\leq Q_l\}$;
		\STATE Compute matrices $\tilde{\bm{W}}_{l}(\bm{x})$, $\bm{P}_{0,l},\ \cdots, \bm{P}_{l,l}$ and vector $\bm{R}_p(\bm{x})$ (see problem (\ref{P-MH-MLS}));
		\STATE $\bm{a}^*_{l}=\tilde{\bm{W}}_{l}\bm{P}_{l}(\bm{P}_{l}^T\tilde{\bm{W}}_{l}\bm{P}_{l})^{-1}\bm{R}_{p}(\bm{x})$;
		\STATE $s^{(l)}(\bm{x})=s^{(l-1)}(\bm{x})+\bm{F}_{l}^{\top}\bm{a}^*_{l}(\bm{x})$;
		\ENDFOR
	\end{algorithmic}
	{\bf Output:} $s^{(0)}(\bm{x}),\ s^{(1)}(\bm{x}),\cdots,\ s^{(L)}(\bm{x})$;
\end{algorithm}

In the next section, we would generalize some of the classical results in Section \ref{sec:2.1} to provide an upper bound for the approximating function $s^{(l)}(\bm{x})$ at any level of MH-MLS.

\subsection{Error estimates for the multilevel Hermite-type moving least squares approximation}
\label{sec:3.2}

To estimate the errors of $s^{(l)}(\bm{x})$ at any level in the proposed multilevel Hermite-type moving least squares (MH-MLS),  we define a local polynomial reproduction of degree $(m,l)$, which is abbreviated as $(m,l)$-LPR, according to Definition \ref{def:LPR}.

\begin{definition}
	\label{def:(m,l)-LPR}
	A process that defines for every family of sets $\{X_k\}^{l}_{k=0}$, where all $X_k\subseteq \Omega$, a family of functions $u_{k,j,i}:\Omega \to \mathbb{R},\ 0\leq k\leq l,\ 1\leq j\leq Q_k,\ 1\leq i\leq N_{k}$, provides a local polynomial reproduction of degree $(m,l)$ on $\Omega$ if there exists constants $h_{k,0},\ C_{k,1},\ C_{k,2}>0$ with $0\leq k\leq l$ such that 
	\begin{itemize}
		\item [(1)] $\sum^l_{k=0}{\sum^{Q_k}_{j=1}{\sum_{i=1}^{N_k}{u_{k,j,i}(\bm{x})D_{k,j}p(\bm{x}_{k,i})			
		}                }                }=p(\bm{x})$ for all $p\in \mathbb{P}^d_m$ and $\bm{x}\in\Omega$, 
		\item [(2)] $\sum_{j=1}^{Q_k}{\sum_{i=1}^{N_k}{|u_{k,j,i}(\bm{x})|}}\leq C_{k,1} h_k^k$ for all $\bm{x}\in\Omega$ and $0\leq k\leq l$,
		\item [(3)] for all $0\leq k\leq l$, $ 1\leq j\leq Q_k$, $1\leq i\leq N_k$, $u_{k,j,i}(\bm{x})=0$, if $\|\bm{x}-\bm{x}_{k,i}\|_2>C_{k,2} h_k$,
	\end{itemize}
	are satisfied for all $\{X_k\}^{l}_{k=0}$ with all $h_k\leq h_{k,0}$.
\end{definition}

If the shape functions of an HQI constitute an $(m,l)$-LPR, we can derive the following upper bound for the error.

\begin{theorem}
	\label{theorem:(m,l)-LPR}
	Suppose that $\Omega\subseteq\mathbb{R}^d$ is bounded and $\bigcup^{l}_{k=0}\bigcup^{Q_k}_{j=1}\{u_{k,j,i}\}_{i=1}^{N_{k}}$ is an $(m,l)$-LPR. Let $s(\bm{x})=\sum^l_{k=0}{\sum^{Q_k}_{j=1}{\sum_{i=1}^{N_k}{u_{k,j,i}(\bm{x})D_{k,j}f(\bm{x}_{k,i})			
	}                }                }$
	. If $f\in C^{m+1}(\Omega^*)$, where $\Omega^*$ is the closure of $\bigcup_{\bm{x}\in\Omega} B(\bm{x},R_l)$ with $
	R_l=\max_{0\le k\le l} C_{k,2}h_k$,then there exists a constant $C$ depending only on the constants in Definition \ref{def:(m,l)-LPR} such that
	$$\|f-s \|_{L_{\infty}(\Omega)}\leq C h^{m+1}_{M}|f|_{C^{m+1}(\Omega^*)},$$
	where $h_M=\max\{h_0,\cdots,h_l\}$.
\end{theorem}

Comparing Definition \ref{def:(m,l)-LPR} with Definition \ref{def:LPR} reveals that Wendland's $m$-LPR is clearly an $(m,0)$-LPR defined by us. Consequently, Lemma \ref{lemma:LPR} can be covered by Theorem \ref{theorem:(m,l)-LPR}, and the two proofs are very similar. Therefore, we place its proof in \ref{ap:A}.

Next, we prove level-by-level that the shape functions $\bigcup^{l}_{k=0}\bigcup^{Q_k}_{j=1}\{a^*_{k,j,i}\}_{i=1}^{N_{k}}$ of $s^{(l)}(\bm{x})$ is an LPR as defined in \ref{def:(m,l)-LPR}, thereby providing the error bound of $s^{(l)}(\bm{x})$ for any $0\leq l\leq L$.

At Step $0$, $s^{(0)}_f(\bm{x})$ is obtained by the classical MLS based on the polynomial space $\mathbb{P}^d_{m_0}$. Therefore, $\{a^*_{0,1,i}(\bm{x})\}_{i=1}^{N_0}$ is an $m_0$-LPR and an $(m_0,0)$-LPR. Meanwhile, one can verify that any $(m,l)$-LPR automatically satisfies the definition of an $(m',l)$-LPR for any $0\le m'\le m$. Therefore, $\{a^*_{0,1,i}(\bm{x})\}_{i=1}^{N_0}$ is a $(0,0)$-LPR.

At Step $l$ with $1 \leq l \leq L$, we suppose that the shape functions $\bigcup^{l-1}_{k=0}\bigcup^{Q_k}_{j=1}\{a^*_{k,j,i}\}_{i=1}^{N_{k}}$ in $s^{(l-1)}_f(\bm{x})$ is an $(l-1,l-1)$-LPR defined as in Definition \ref{def:(m,l)-LPR}. Next, we begin to prove that at Step $l$, the family of functions $\bigcup^{l}_{k=0}\bigcup^{Q_k}_{j=1}\{a^*_{k,j,i}\}_{i=1}^{N_{k}}$ obtained via the standard update from the previous section must be an $(\tilde{m}_{l},l)$-LPR. To this end, we need to introduce one definition and three lemmas.

Let $V$ be a finite-dimensional normed linear space and $\Lambda$ a nonempty finite subset of its dual space $V^*$, with $|\Lambda|=n$.
\begin{definition}
	\label{def:NS}
	For given $V$ and $\Lambda$, define a map $S:V\to T(V)\subseteq\mathbb{R}^n$ by $S(v)=(\lambda(v))_{\lambda\in\Lambda}$. If $S$ is injective, then $\Lambda$ is called a norming set for $V$, and $S$ is referred to as the sampling operator.
\end{definition}
Since $S$ is injective, we can define the norms of both $S$ and $S^{-1}$, where
\begin{equation*}
	\|S^{-1}\|=\sup_{\bm{z}\in S(V)\setminus\{0\}}{\frac{\|S^{-1}(\bm{z})\|_V}{\|\bm{z}\|_{\mathbb{R}^n}}}=\sup_{v\in V\setminus\{0\}}{\frac{\|v\|_V}{\|S(v)\|_{\mathbb{R}^n}}}.
\end{equation*}

\begin{lemma}
	\label{lemma:BT}
	Suppose $V$ is a finite-dimensional normed linear space and $\Lambda=\{\lambda_i\}^n_{i=1}$ is a norming set for $V$, $S$ being the corresponding sampling operator. Then for any $\lambda\in V^*$, there exists a vector $\bm{u}\in\mathbb{R}^n$ depending only on $\lambda$ such that for all $v\in V$,
	\begin{equation*}
		\lambda(v)=\sum_{i=1}^{n}u_i\lambda_i(v),
	\end{equation*}
	and
	\begin{equation*}
		\|\bm{u}\|_{{\mathbb{R}^{n}}^*}\le\|\lambda\|_{V^*}\|S^{-1}\|.
	\end{equation*}
\end{lemma}

\begin{lemma}
	\label{lemma:Cone}
	Suppose that $C=C(\bm{x}_0, \bm{\xi}, \theta, r_c)$ is a cone with angle $\theta \in (0,\pi/5]$ and $r_c>0$. Then
	C satisfies a cone condition with angle $\tilde{\theta}=\theta$ and radius 
	\begin{equation*}
		\tilde{r}_c=\frac{3\sin \theta}{4(1+\sin \theta)}r_c.
	\end{equation*}
\end{lemma}

\begin{lemma}
	\label{lemma:Norming Set}
	Suppose $\Omega\subseteq\mathbb{R}^d$ is compact and satisfies an interior cone condition with angle $\theta\in(0,\pi/2)$ and radius $r_c>0$.  Let $\bm{m}\in \mathbb{N}$ be fixed. Suppose $h>0$ and the set $X=\{\bm{x}_1\cdots \bm{x}_N\} \subseteq \Omega$ satisfy
	\begin{itemize}
		\item [(1)] $h\leq\frac{r_c \sin \theta}{4(1+\sin \theta)m^2}$,
		\item [(2)] for every $B(\bm{x},h)\subseteq \Omega$ there is a center $\bm{x}_j\in X\bigcap B(\bm{x},h)$;
	\end{itemize}
	then $Z=\{\delta_{\bm{x}}:\bm{x}\in X\}$is a norming set for $\mathbb{P}^d_{m}|\Omega$ and the norm of the inverse of the associated sampling operator is bounded by 2.
\end{lemma}

The proofs of these lemmas follow standard arguments and they are also directly used in many theoretical analyses of MLS \cite{Mirzaei2011,Mirzaei2015,Mirzaei2016,Mirzaei2017}. Therefore, we omit the proofs of them. With these results, we can present the following theorem.

\begin{theorem}
	\label{theorem:Bu}
	Let the fill distance $h_l$ of point set $X_l$ satisfy $h_l\le h_{\theta,m_l,r_c}$, where $h_{\theta,m_l,r_c}$ is defined as in Proposition \ref{Prop:monh}. Suppose that an $(l-1,l-1)$-LPR exists, with corresponding error functional $R^{(l-1)}_{\bm{x}}$ as in (\ref{equa:R}). Then there exist constant $\tilde{C}_{l,1}$ such that for every $\bm{x}\in\Omega$ we can find a family of functions $\bigcup^{Q_l}_{j=1}\{u_{l,j,i}(\bm{x})\}^{N_l}_{i=1}$ depending only on $\bm{x}$ with
	\begin{itemize}
		\item[(1)]  $\sum^{Q_l}_{j=1}\sum^{N_l}_{i=1}u_{l,j,i}(\bm{x})D_{l,j}p(\bm{x}_{l,i})=R^{(l-1)}_{\bm{x}}(p)$ for all $p\in T_l$ and $\bm{x}\in\Omega$, where $T_l=\text{span}\{\bm{x}^{\bm{\alpha}}\mid l\le|\bm{\alpha}|\le\tilde{m}_l\}$,
		\item[(2)] $\sum_{j=1}^{Q_l}\sum_{i=1}^{N_l}|u_{l,j,i}(\bm{x})|\le\tilde{C}_{l,1}h_l^l$ for all $\bm{x}\in\Omega$,
		\item[(3)] for any $1\le i\le N_l$, if $\bm{x}\in\Omega$ and $\|\bm{x}-\bm{x}_{l,i}\|_2>C_{\theta,m_l}h_l$, then $u_{l,j,i}(\bm{x})=0$ for all $1\le j\le Q_l$.
	\end{itemize}
\end{theorem}

\begin{proof}
	Without restriction we may assume $\theta \leq \pi/5$ in the interior cone condition. Since $h_l \le h_{\theta,m_l,r_c}$, it follows from the definitions of $h_{\theta,m_l,r_c}$ and $C_{\theta,m_l}$ that $C_{\theta,m_l}h_l < r_c$. Then, based on the fact that $\Omega$ satisfies the interior cone condition, for every $\bm{x}\in\Omega$, we can find a cone $C(\bm{x})=C(\bm{x}, \bm{\xi}, \theta, C_{\theta,m_l}h_l)$, that is completely contained in $\Omega$. By Lemma \ref{lemma:Cone}, the cone $C(\bm{x})$ itself satisfies a cone condition with angle $\theta$ and radius
	\begin{equation*}
	\tilde{r}_c=\frac{3\sin \theta}{4(1+\sin \theta)}C_{\theta,m_l}h_l.
   \end{equation*}
	It is easy to verify that $Y = X_l \cap C(\bm{x})$ satisfies the conditions of Lemma \ref{lemma:Norming Set} on $C(\bm{x})$. Therefore, $Z = \{\delta_{\bm{x}}: \bm{x} \in Y\}$ is a norming set for $\mathbb{P}^d_{m_l}|C(\bm{x})$.
	
	Let $I(\bm{x}):=\{i\in \{1\cdots,N_l\}:\bm{x}_{l,i}\in Y\}$ and suppose the number of indicators in $I(\bm{x})$ is $n$. Let $\Lambda_{\bm{x}}=\{\delta_{l,i}D_{l,j}:1\le j\le Q_l, i\in I(\bm{x})\}$ and define a map $S_{\bm{x}}$ on $T_l$ by $S_{\bm{x}}(p)=(D_{l,j}p(\bm{x}_{l,i}))_{1\le j\le Q_l, i\in I(\bm{x})}$.
	
	Recall that $T_l=\text{span}\{\bm{x}^{\bm{\alpha}}:l\le|\bm{\alpha}|\le\tilde{m}_l\}$. Because $Z = \{\delta_{\bm{x}}: \bm{x} \in Y\}$ is a norming set for $\mathbb{P}^d_{m_l}|C(\bm{x})$, for any $p\in T_l\setminus\{0\}$, using the same analysis as in the proof of Theorem \ref{theorem:S-MH-k+1}, it can be found out that $\{D_{l,j}p(\bm{x}_{l,i}):i\in I(\bm{x}), 1\le j\le Q_l\}$ are not all zero. Hence $\Lambda_{\bm{x}}$ is a norming set for $T_l$. And it is easy to verify that the semi-norm $|\cdot|_{C^l(C(\bm{x}))}$ becomes a norm on $T_l$.
		
	Meanwhile, we know that $R^{(l-1)}_{\bm{x}}$ is a bounded linear functional on $T_l$. By Lemma \ref{lemma:BT}, there exists a family of real numbers $\{\tilde{u}_{j,i}(\bm{x})\}_{1\le j\le Q_l, i\in I(\bm{x})}$ depending only on $\bm{x}$ such that for all $p\in T_l$,
	\begin{equation*}
		R^{(l-1)}_{\bm{x}}(p)=\sum^{Q_{l}}_{j=1}\sum_{i\in I(\bm{x})}\tilde{u}_{j,i}(\bm{x})D_{l,j}p(\bm{x}_{l,i}),
	\end{equation*}
	and
	\begin{equation}
		\label{equ:Bu}
		\|\tilde{\bm{u}}\|_{{\mathbb{R}^{n}}^*}\le\|R^{(l-1)}_{\bm{x}}\|_{T_l^*}\|S_{\bm{x}}^{-1}\|.
	\end{equation}
	Using the $\ell_\infty$ norm on $\mathbb{R}^n$ and $|\cdot|_{C^l(C(\bm{x}))}$ on $T_l$, we have
	\begin{equation*}
		\|R^{(l-1)}_{\bm{x}}\|_{T_l^*}=\sup_{p\in T_l\setminus\{0\}}\frac{|R^{(l-1)}_{\bm{x}}(p)|}{|p|_{C^l(C(\bm{x}))}},
	\end{equation*}
	\begin{equation*}
		\|S_{\bm{x}}^{-1}\|=\sup_{p\in T_l\setminus\{0\}}\frac{|p|_{C^l(C(\bm{x}))}}{\|S_{\bm{x}}(p)\|_{\ell_\infty(\mathbb{R}^n)}}.
	\end{equation*}
	
	For any $p\in T_l\setminus\{0\}$, because the cone $C(\bm{x})$ satisfies a cone condition with angle $\theta$ and radius $\tilde{r}_c$, by Theorem \ref{theorem:(m,l)-LPR}, there exists a constant $B_{l-1}$ independent of $p$ and $C(\bm{x})$ such that
	$$|R^{(l-1)}_{\bm{x}}(p)|\le B_{l-1} \tilde{h}_M^l|p|_{C^l(C(\bm{x})^*)},$$
	where $\tilde{h}_M=\max\{h_0,\cdots,h_{l-1}\}$ and $C(\bm{x})^* = \bigcup_{\bm{y}\in C(\bm{x})} B(\bm{y},R_{l-1})$
    with $R_{l-1}=\max_{0\le k\le l-1} C_{k,2}h_k$.
    
    Let $R=C_{\theta,m_l}h_l \leq r_c$. Because $C(\bm{x})=C(\bm{x}, \bm{\xi}, \theta, C_{\theta,m_l}h_l)$ is a cone, we can find two closed ball $B_1=B(\bm{c},\rho_1)$ and $B_2=B(\bm{c},\rho_2)$, where 
    \begin{equation*}
    	\label{equ:concentric-balls}
    	\bm{c}
    	=\bm{x}+\frac{R}{1+\sin\theta}\bm{\xi},\qquad \rho_1
    	=\frac{R\sin\theta}{1+\sin\theta}, \qquad \rho_2=R+R_{l-1},
    \end{equation*} such that $B_1 \subset C(\bm{x}) \subset C(\bm{x})^* \subset B_2$ holds. The verification of this containment relationship is presented in Appendix \ref{ap:B}.
    
    For any $1\leq j\leq Q_l$, $D_{l,j}p\in\mathbb{P}_{m_l}^d$, then according to the growth inequality of the polynomials on the sphere as stated in Appendix \ref{ap:C}, there is 
    \begin{equation*}
    	\|D_{l,j}p\|_{L^\infty(B_2)}
    	\leq
    	\left(\frac{2\rho_2}{\rho_1}\right)^{m_l}
    	\|D_{l,j}p\|_{L^\infty(B_1)}.
    \end{equation*}
    Based on the inclusion relationship $B_1 \subset C(\bm{x}) \subset C(\bm{x})^* \subset B_2$ and the arbitrariness of $D_{l,j}$, it is easy to know
    \begin{equation*}
    |p|_{C^l(C(\bm{x})^*)}\leq \left(\frac{2(1+\sin\theta)}{\sin\theta}
    \left(1+\frac{R_{l-1}}{R}\right)
    \right)^{m_l} |p|_{C^l(C(\bm{x}))}.
    \end{equation*}
    
	Let \(l'\in\{0,\ldots,l-1\}\) be an index at which the maximum defining \(R_{l-1}\) is attained. It is easy to know that the index $l'$ only depends on the sets $X_0,\cdots, X_{l-1}$. Define $C_{l,2,M}=\max_{0\le k\le l-1} C_{k,2}$. According to Assumption \ref{Assu:h}, there is $c_1 h_{l'} \le h_0 \le c_2 h_{l'}$ and $c_1 h_l \le h_0 \le c_2 h_l$. Thus we can know
	$$
	\frac{R_{l-1}}{R}\leq \frac{c_2}{c_1} \frac{C_{l,2,M}}{C_{\theta,m_l}}.
	$$
	Using a similar analysis, we obtain $\tilde{h}_M \leq (c_{2}/c_{1}) h_l$. In summary, we can obtain the following bound on $\|R^{(l-1)}_{\bm{x}}\|_{T^*_l}$ as
	\begin{equation}
		\label{equ:Bound of R_x}
		\|R^{(l-1)}_{\bm{x}}\|_{T^*_l} \le B_{l-1} K_l \left(\frac{c_{2}}{c_{1}}\right)^l h_l^l,
	\end{equation}
	where 
	\begin{equation*}
      K_l=\left(\frac{2(1+\sin\theta)}{\sin\theta}
      \left(1+\frac{c_2}{c_1} \frac{C_{l,2,M}}{C_{\theta,m_l}}\right)
      \right)^{m_l}.
	\end{equation*}
 
    The estimate of $\|S_{\bm{x}}^{-1}\|$ is slightly simpler. Recall that $Z = \{\delta_{\bm{x}}: \bm{x} \in Y\}$ is a norming set for $\mathbb{P}^d_{m_l}|C(\bm{x})$ and according to Lemma \ref{lemma:Norming Set}, the norm of the inverse of the associated sampling operator is bounded by 2. This conclusion has a commonly used reasoning in the theoretical analysis of MLS, that is, for any $p \in \mathbb{P}^d_{m_l}$, there exists $\bm{x}_{l,i'} \in Y$ such that
	\begin{equation}
		\label{equ:p}
			|p(\bm{x}_{l,i'})|\ge\frac{\|p\|_{L_\infty(C(\bm{x}))}}{2}.
	\end{equation}
	This inequality can be obtained simply by applying Markov's inequality, which is restricted to be on a straight line. However, since the analysis requires other lemmas, we omit it here. Interested readers can refer to the proof of Theorem 3.8 in \cite{Wendland2004}.
	
	For any $p\in T_l\setminus\{0\}$, suppose that $j'$ satisfies $|p|_{C^{l}(C(\bm{x}))} = \max_{1\leq j\leq Q_l} \|D_{l,j}p\|_{L_{\infty}(C(\bm{x}))}$, reaching the maximum value, that is, $|p|_{C^{l}} = \|D_{l,j'}p\|_{L_{\infty}(C(\bm{x}))}$. Then obviously, $D_{l,j'}p \neq 0$ and $D_{l,j'}p \in \mathbb{P}^d_{m_l}$. According to (\ref{equ:p}), we know there exists $\bm{x}_{l,i'} \in Y$
	such that
	\begin{equation*}
		|D_{l,j'}p(\bm{x}_{l,i'})|\ge\frac{\|D_{l,j'}p\|_{L_\infty(C(\bm{x}))}}{2}=\frac{|p|_{C^{l}(C(\bm{x}))}}{2}.
	\end{equation*}
    Therefore, for any $p\in T_l\setminus\{0\}$, we always have
	\begin{align*}
		\label{equ:Bound of S_x}
		\|S_{\bm{x}}(p)\|_{\ell_\infty(\mathbb{R}^n)}&\ge|D_{l,j'}p(\bm{x}_{l,i'})|\\
		&\ge\frac{1}{2}|p|_{C^l(C(\bm{x}))}.
	\end{align*}
	
	Combining the results with (\ref{equ:Bu}) and (\ref{equ:Bound of R_x}), we obtain
	$$\|\tilde{u}\|_{{\mathbb{R}^{n}}^*}=\sum_{j=1}^{Q_l}\sum_{i\in I(\bm{x})}|\tilde{u}_{j,i}(\bm{x})|\le 2B_{l-1} K_l \left(\frac{c_{2}}{c_{1}}\right)^l h_l^l,$$
	since $\mathbb{R}^n$ is equipped with the $\ell_\infty$ norm, ${\mathbb{R}^{n}}^*$ naturally uses the $\ell_1$ norm.
	
	It is worth noting that although the definitions of $\Lambda_{\bm{x}}$, $S_{\bm{x}}$, and $R^{(l-1)}_{\bm{x}}$ depend on $\bm{x}$, the upper bound for $\sum_{j=1}^{Q_l}\sum_{i\in I(\bm{x})}|\tilde{u}_{j,i}(\bm{x})|$ is independent of $\bm{x}$. With these results, it is natural to define, for any $\bm{x}\in\Omega$,
	\begin{equation*}
		u_{l,j,i}(\bm{x})=\begin{cases}
			\tilde{u}_{j,i}(\bm{x}), & \text{if } \bm{x}_{l,i}\in C(\bm{x}),\\[4pt]
			0, & \text{otherwise.}
		\end{cases}
	\end{equation*}
	Because $C(\bm{x})\subset B(\bm{x},C_{\theta,m_l}h_l)$, $\bigcup^{Q_l}_{j=1}\{u_{l,j,i}(\bm{x})\}^{N_l}_{i=1}$ satisfies condition (3) of Theorem \ref{theorem:Bu}. And it is easy to see that for any $p\in T_l$ and $\bm{x}\in\Omega$,
	\begin{align*}
		\sum^{Q_l}_{j=1}\sum_{i=1}^{N_l}u_{l,j,i}(\bm{x})D_{l,j}p(\bm{x}_{l,i}) &= \sum^{Q_l}_{j=1}\sum_{i\in I(\bm{x})}\tilde{u}_{j,i}(\bm{x})D_{l,j}p(\bm{x}_{l,i})\\
		&=R^{(l-1)}_{\bm{x}}(p).
	\end{align*}
	Thus condition (1) of Theorem \ref{theorem:Bu} is satisfied. Moreover,
	\begin{align*}
		\sum_{j=1}^{Q_l}\sum^{N_l}_{i=1}|u_{l,j,i}(\bm{x})|&=\sum_{j=1}^{Q_l}\sum_{i\in I(\bm{x})}|\tilde{u}_{j,i}(\bm{x})|\\
		&=\|\tilde{u}\|_{{\mathbb{R}^{n}}^*}\\
		&\le 2B_{l-1} K_l \left(\frac{c_{2}}{c_{1}}\right)^l h_l^l.
	\end{align*}
	Clearly, letting $\tilde{C}_{l,1}=2B_{l-1} K_l \left(\frac{c_{2}}{c_{1}}\right)^l$, which only depends on $\Omega$, point sets $X_0,\cdots, X_{l-1}$ and $m_l$, proves that $\bigcup^{Q_l}_{j=1}\{u_{l,j,i}(\bm{x})\}^{N_l}_{i=1}$ satisfies condition (2) of Theorem \ref{theorem:Bu}.
\end{proof}

With Theorem \ref{theorem:Bu}, we can prove that at Step $l$, $\bigcup^{l}_{k=0}\bigcup^{Q_k}_{j=1}\{a^*_{k,j,i}\}_{i=1}^{N_{k}}$ obtained via the standard update from the previous section must be an $(\tilde{m}_{l},l)$-LPR.

\begin{theorem}
	\label{theorem:(m,l)-LPR-MH-MLS}
	Suppose $\bigcup^{l-1}_{k=0}\bigcup^{Q_k}_{j=1}\{a_{k,j,i}\}_{i=1}^{N_{k}}$ is an $(l-1,l-1)$-LPR obtained by some process on sets $X_0,\cdots,X_{l-1}$. For any quasi-uniform $X_l \subseteq \Omega$ with $h_{l}\leq h_{\theta,m_l,r_c}$, set the support radius as $r=2C_{\theta,m_l}h_{l}$,and the solution to problem (\ref{P-MH-MLS}) for any $\bm{x}\in\Omega$ is $\bm{a}^*_l(\bm{x})$. Then $\bigcup^{l}_{k=0}\bigcup^{Q_k}_{j=1}\{a^*_{k,j,i}(\bm{x})\}_{i=1}^{N_{k}}$ is an $(\tilde{m}_l,l)$-LPR. 
\end{theorem}

\begin{proof}
	Recall the notation $\mathbb{P}^d_{\tilde{m}_l}=\mathbb{P}^d_{l-1}\oplus T_l$. Therefore, for any $p\in\mathbb{P}^d_{\tilde{m}_l}$, there exists a unique pair $p_1\in\mathbb{P}^d_{l-1}$, $p_2\in T_l$ such that $p=p_1+p_2$. Then we have
	\begin{align*}
		\sum^{l}_{k=0}\sum^{Q_k}_{j=1}\sum_{i=1}^{N_k}a^*_{k,j,i}(\bm{x})D_{k,j}p(\bm{x}_{k,i}) &=\sum^{l}_{k=0}\sum^{Q_k}_{j=1}\sum_{i=1}^{N_k}a^*_{k,j,i}(\bm{x})D_{k,j}p_1(\bm{x}_{k,i})\\
		&\qquad+\sum^{l}_{k=0}\sum^{Q_k}_{j=1}\sum_{i=1}^{N_k}a^*_{k,j,i}(\bm{x})D_{k,j}p_2(\bm{x}_{k,i})\\
		&=\sum^{l-1}_{k=0}\sum^{Q_k}_{j=1}\sum_{i=1}^{N_k}a^*_{k,j,i}(\bm{x})D_{k,j}p_1(\bm{x}_{k,i})\\
		&\qquad+\sum^{l}_{k=0}\sum^{Q_k}_{j=1}\sum_{i=1}^{N_k}a^*_{k,j,i}(\bm{x})D_{k,j}p_2(\bm{x}_{k,i}).
	\end{align*}
	Because $\bigcup^{l-1}_{k=0}\bigcup^{Q_k}_{j=1}\{a_{k,j,i}\}_{i=1}^{N_{k}}$ is an $(l-1,l-1)$-LPR, the first sum in the last row is equal to  $p_1(\bm{x})$. By the constraints of problem (\ref{P-MH-MLS}), since $p_2\in T_l$, we must have
	\begin{equation*}
		\sum^{Q_l}_{j=1}\sum_{i=1}^{N_l}a^*_{l,j,i}(\bm{x})D_{l,j}p_2(\bm{x}_{l,i})=p_2(\bm{x})-\sum^{l-1}_{k=0}\sum^{Q_k}_{j=1}\sum_{i=1}^{N_k}a^*_{k,j,i}(\bm{x})D_{k,j}p_2(\bm{x}_{k,i}).
	\end{equation*}
	Therefore, for any $p\in\mathbb{P}^d_{\tilde{m}_l}$ and $\bm{x}\in\Omega$, we always have
	$$\sum^{l}_{k=0}\sum^{Q_k}_{j=1}\sum_{i=1}^{N_k}a^*_{k,j,i}(\bm{x})D_{k,j}p(\bm{x}_{k,i})=p(\bm{x}),$$
	i.e., $\bigcup^{l}_{k=0}\bigcup^{Q_k}_{j=1}\{a^*_{k,j,i}\}_{i=1}^{N_{k}}$ satisfies condition (1) of Definition \ref{def:(m,l)-LPR}.
	
	According to Theorem \ref{theorem:S-MH-k+1}, we know that $\bm{a}^*_l=\tilde{\bm{W}}_{l}\bm{P}_l(\bm{P}_l^T\tilde{\bm{W}}_{l}\bm{P}_l)^{-1}\bm{R}_p(\bm{x})$. It is then straightforward to see that $a^*_{l,j,i}(\bm{x})$ equals the $(j-1)N_l+i$-th row of $\tilde{\bm{W}}_l$ multiplied by the remaining part. Moreover, $\tilde{\bm{W}}_{l}$ is a diagonal matrix, which consists of $Q_l$ diagonal blocks, each being $\bm{W}_l$. Therefore, we obtain that for any $j,i$, there is
	\begin{equation*}
		a^*_{l,j,i}(\bm{x})=\omega_{l,i}(\bm{x}) D_{l,j}\bm{p}_l(\bm{x}_{l,i})^{\top} (\bm{P}_l^T\tilde{\bm{W}}_l\bm{P}_l)^{-1}\bm{R}_p(\bm{x}).
	\end{equation*}
	Obviously, the support region of $a^*_{l,j,i}(\bm{x})$ lies within the support region of $\omega_{l,i}(\bm{x})$. Therefore, setting $C_{l,2}=2C_{\theta,m_l}$ ensures that the family $\bigcup^{l}_{k=0}\bigcup^{Q_k}_{j=1}\{a^*_{k,j,i}\}_{i=1}^{N_{k}}$ satisfies condition (3) in Definition \ref{def:(m,l)-LPR}. 
	
	Define $I(\bm{x}):=\{i\in \{1\cdots,N_l\}:\bm{x}_{l,i}\in B(\bm{x},r_l)\}$. According to Theorem \ref{theorem:Bu}, there exists a family of functions $\bigcup^{Q_l}_{j=1}\{u_{l,j,i}(\bm{x})\}^{N}_{i=1}$ satisfying the three conditions. Note that the support radius of any $u_{l,j,i}(\bm{x})$ is less than $r_l/2$, so we define $\tilde{I}(\bm{x}):=\{i\in \{1\cdots,N_l\}:\bm{x}_{l,i}\in B(\bm{x},r_l/2)\}$.
	
	Let $\bm{u}_l=(\bm{u}^\top_{l,1},\cdots,\bm{u}^\top_{l,Q})^\top$. Clearly it satisfies the constraints of problem (\ref{P-MH-MLS}). By the optimality of $\bm{a}^*_l(\bm{x})$, for any $\bm{x}\in\Omega$ we have
	\begin{equation*}
		\sum^{Q_l}_{j=1}\sum_{i\in I(\bm{x})}\left(a^*_{l,j,i}(\bm{x})\right)^2\frac{1}{\omega_{l,i}(\bm{x})}\le\sum^{Q_l}_{j=1}\sum_{i\in\tilde{I}(\bm{x})}\left(u_{l,j,i}(\bm{x})\right)^2\frac{1}{\omega_{l,i}(\bm{x})}.
	\end{equation*}
	By the Cauchy-Schwarz inequality,
	\begin{align*}
		\sum^{Q_l}_{j=1}\sum_{i=1}^{N_l}|a^*_{l,j,i}(\bm{x})| &=\sum^{Q_l}_{j=1}\sum_{i\in I(\bm{x})}|a^*_{l,j,i}(\bm{x})|\\
		&\le\left(\sum^{Q_l}_{j=1}\sum_{i\in I(\bm{x})}\left(a^*_{l,j,i}(\bm{x})\right)^2\frac{1}{\omega_{l,i}(\bm{x})}\right)^{1/2}\left(\sum^{Q_l}_{j=1}\sum_{i\in I(\bm{x})}\omega_{l,i}(\bm{x})\right)^{1/2}\\
		&\le\left(\sum^{Q_l}_{j=1}\sum_{i\in\tilde{I}(\bm{x})}\left(u_{l,j,i}(\bm{x})\right)^2\frac{1}{\omega_{l,i}(\bm{x})}\right)^{1/2}\left(\sum^{Q_l}_{j=1}\sum_{i\in I(\bm{x})}\omega_{l,i}(\bm{x})\right)^{1/2}.
	\end{align*}
	
	Recall from Remark \ref{Remk:Weightfunction} that for any $i$, $\omega_{l,i}(\bm{x})=\phi_l(\|\bm{x}-\bm{x}_{l,i}\|_2/r_l)$, where $\phi_l$ is a given nonnegative bounded univariate function with support $[0,1]$ and positive values in $[0,1/2]$. Define $\omega_{\max}=\|\phi_l\|_{L_\infty([0,1])}$ and $\omega_{\min}:=\min_{s\in[0,1/2]}\phi_l(s)$. Then
	\begin{align*}
		\sum^{Q_l}_{j=1}\sum_{i\in\tilde{I}(\bm{x})}\left(u_{l,j,i}(\bm{x})\right)^2\frac{1}{\omega_{l,i}(\bm{x})}&\le\frac{1}{\omega_{\min}}\sum^{Q_l}_{j=1}\sum_{i\in\tilde{I}(\bm{x})}\left(u_{l,j,i}(\bm{x})\right)^2\\
		&\le\frac{1}{\omega_{\min}}\left(\sum^{Q_l}_{j=1}\sum_{i\in\tilde{I}(\bm{x})}|u_{l,j,i}(\bm{x})|\right)^2\\
		&\le\frac{\tilde{C}^2_{l,1}}{\omega_{\min}}h_l^{2l},
	\end{align*}
	where $\tilde{C}_{l,1}$ is the constant from Theorem \ref{theorem:Bu}.
	
	Since $X_l$ is quasi-uniform, there exists a constant $c_{qu}$ such that $c_{qu}q_l\ge h_l$, where $q_l$ is the separation distance of $X_l$. Analysis shows that the number of elements in $I(\bm{x})$, denoted $|I(\bm{x})|$, satisfies $|I(\bm{x})|\le(1+2C_{\theta,m_l,r_c})^d$. A detailed derivation can be found at the end of the proof of Theorem 4.7 in \cite{Wendland2004}.
	
	Therefore,
	\begin{equation*}
		\sum^{Q_l}_{j=1}\sum_{i\in I(\bm{x})}\omega_{l,i}(\bm{x})\le Q_l(1+2C_{\theta,m_l,r})^d\omega_{\max}.
	\end{equation*}
	
	Let $C_{l,1}=\sqrt{\frac{Q_l\omega_{\max}}{\omega_{\min}}}(1+2C_{\theta,m_l,r})^{d/2}\tilde{C}_{l,1}$ which is independent of $\bm{x}$. Then for any $\bm{x}\in\Omega$,
	\begin{equation*}
		\sum^{Q_l}_{j=1}\sum_{i=1}^{N_l}|a^*_{l,j,i}(\bm{x})|\le C_{l,1}h_l^l.
	\end{equation*}
	Since $\bigcup^{l-1}_{k=0}\bigcup^{Q_k}_{j=1}\{a^*_{k,j,i}\}_{i=1}^{N_k}$ is a $(l-1,l-1)$-LPR, we conclude that $\bigcup^{l}_{k=0}\bigcup^{Q_k}_{j=1}\{a^*_{k,j,i}\}_{i=1}^{N_k}$ satisfies condition (2) of Definition \ref{def:(m,l)-LPR}.
	
	Obviously, let $h_{k,0}=h_{\theta,m_k,r_c}$, for any $0\le k\le l$, then $\bigcup^{l}_{k=0}\bigcup^{Q_k}_{j=1}\{a^*_{k,j,i}(\bm{x})\}_{i=1}^{N_{k}}$ is an $(\tilde{m}_l,l)$-LPR.
\end{proof}

At Step $1$, because $\{a^*_{0,1,i}(\bm{x})\}_{i=1}^{N_0}$ is a $(0,0)$-LPR, then  according to Theorem \ref{theorem:(m,l)-LPR-MH-MLS} above and we can obtain a $(\tilde{m}_1,1)$-LPR, $\bigcup^{1}_{k=0}\bigcup^{Q_k}_{j=1}\{a^*_{k,j,i}(\bm{x})\}_{i=1}^{N_{k}}$, by solving problem (\ref{P-MH-MLS}). It should be noted that $\tilde{m}_1=1+m_1\ge 1$, so it is necessarily also a $(1,1)$-LPR, which ensures that the conditions of Theorem \ref{theorem:(m,l)-LPR-MH-MLS} remain satisfied at Step $2$. By the same reasoning, we obtain the following corollary.

\begin{corollary}
	\label{corol:MH-MLS}
	Let $\Omega\subseteq\mathbb{R}^d$ be compact and satisfy an interior cone condition with angle $\theta\in(0,\pi/2)$ and radius $r_c$. Fix $m_0,\cdots, m_L \in \mathbb{N}$. For any quasi-uniform $X_0, X_1, \cdots,X_L \subseteq \Omega$, if for any $0\leq l\leq L$, $h_{l}\leq h_{\theta,m_l,r_c}$ and at Step $l$ the radius of the weight function in problem (\ref{P-MH-MLS}) is $r=2C_{\theta,m_l}h_{l}$, then the shape functions $\bigcup^{l}_{k=0}\bigcup^{Q_k}_{j=1}\{a^*_{k,j,i}(\bm{x})\}_{i=1}^{N_{k}}$ in $s^{(l)}_f(\bm{x})$ form an $(\tilde{m}_l,l)$-LPR. Moreover, there exists a constant $B_l$ that can be computed explicitly such that for all $f\in C^{\tilde{m}_l+1}(\Omega^*)$, the approximation error is bounded as follows:
	$$\|f-s^{(l)}_f \|_{L_{\infty}(\Omega)}\leq B_l h_M^{\tilde{m}_l+1}|f|_{C^{\tilde{m}_l+1}(\Omega^*)},$$
	where $h_M=\max\{h_0,\cdots,h_l\}$.
\end{corollary}

Corollary \ref{corol:MH-MLS} provides error bounds not only for the final MH-MLS approximation $s^{(L)}_f$, but also for the intermediate approximations $s^{(0)}_f, s^{(1)}_f, \cdots, s^{(L-1)}_f$. For any $0\leq l\leq L$, the approximation order of $s^{(l)}_f$ is $\tilde{m}_l+1=m_l+l+1$. 

\begin{remark}
	\label{Remk:MH-MLS}
	Just as stated in Remark \ref{Remk:mk}, $m_0$ can be the maximum value that can make $X_0$ satisfy Proposition \ref{Prop:monh}, then the highest approximation order of the original MLS, which is our $s_f^{(0)}$, is $m_0 + 1$. In our multilevel method, as long as the $m_l$ of $X_l$ at level $l$ can satisfy the condition that $m_l + l > m_0$, the order of $s_f^{(l)}$ to be higher than that of $s_f^{(0)}$, thereby improving the accuracy compared to MLS. An overly sparse high-order sampling point set contributes very little to the approximation, which is intuitive. Corollary \ref{corol:MH-MLS} also reveals that, based on  sparse $\{X_l\}^L_l$ which means  $\{m_l\}^L_l$ are small, our multilevel method has a unique solution at each step, and the final approximation order is $\tilde{m}_L + 1$. Here, $\tilde{m}_L$ can be larger than all of the $\{m_l\}^L_l$. This is consistent with the motivation of H-MLS in Remark \ref{Remk:H-MLS}.
\end{remark}

The setting of $m_0, m_1, \cdots, m_L$ not only affects the approximation order of $\{s_f^{(l)}\}^{L}_{l=0}$, but also influences the computational cost and the required information, which leads to the next subsection.
\subsection{The Shepard update and the skipping update}
\label{sec:3.3}
A comparison of the MH-MLS computational process with the theoretical analysis in Theorem \ref{theorem:(m,l)-LPR-MH-MLS} reveals an interesting observation. At Step $(l-1)$ we obtain a $(\tilde{m}_{l-1},l-1)$-LPR. Yet when computing Step $l$, a $(l-1,l-1)$-LPR suffices theoretically to produce a $(\tilde{m}_l,l)$-LPR. This implies that if one only cares about the approximation order of the final $s^{(L)}_f$, the choices of $m_0, m_1,\cdots, m_{L-1}$ are flexible according to Remark \ref{Remk:mk}.

Based on this observation, we see that at any Step $0\le l\le L-1$, the selection of $m_l$ does not affect the theoretical analysis in the previous section. It only influences the dimension of the approximation space $T_l$ in problem (\ref{P-MH-MLS}) and thus the computational cost. Consequently, to reduce computation we can set $m_l=0$ for $0\le l\le L-1$ and control the approximation capability of the final $s^{(L)}_f$ solely through $m_L$. Therefore, in this section, we can propose two strategies that are different from the standard update, which are respectively called the Shepard update and the skipping update.

At Step $0$, for any given $\bm{x}\in\Omega$, let the polynomial space in problem (\ref{P2-MLS}) be chosen as $\mathbb{P}^d_{0}$ and the support radius of the weight function be $r_0=2C_{\theta,0}h_0$. In this case, the MLS problem becomes a Shepard problem \cite{Shepard1968}, and according to formula (\ref{equ:ShepardShapeFunctions}), its explicit solution can be obtained. Denoting the solution by $\{a^*_{0,1,i}(\bm{x})\}^{N_0}_{i=1}$, we have for any $1\le i\le N_0$,
\begin{equation*}
	a^*_{0,1,i}(\bm{x})=\frac{\omega_{0,i}(\bm{x})}{\sum_{j=1}^{N_0}\omega_{0,j}(\bm{x})}.
\end{equation*}
Therefore, the corresponding $s^{(0)}_f$ is
\begin{equation*}
	s^{(0)}_f(\bm{x}):=\sum_{i=1}^{N_0}{a^*_{0,1,i}(\bm{x}) f(\bm{x}_{0,i})}=\sum_{i=1}^{N_0}{\frac{\omega_{0,i}(\bm{x})f(\bm{x}_{0,i})} { \sum_{j=1}^{N_0} {\omega_{0,j}(\bm{x})}}
	}.
\end{equation*}
Clearly, $\{a^*_{0,1,i}(\bm{x})\}^{N_0}_{i=1}$ is a $(0,0)$-LPR. If at Step $l$ we set $m_l=0$, then by Theorem \ref{theorem:S-MH-k+1} above we have the following corollary.
\begin{corollary}
	\label{coro:S-MH-k+1}
	Suppose that in problem (\ref{P-MH-MLS}), $m_l=0$ and for all $i$, let $\omega_{l,i}(\bm{x})$ be generated from the same univariate function $\phi_{l}$ with support radius $r_{l}=2C_{\theta,0}h_{l}$. Then for any $\bm{x}\in\Omega$, the problem has a unique solution $\bm{a}^*_{l}$, where 
	\begin{equation*}
		a^*_{l,j,i}(\bm{x})=\frac{\omega_{l,i}(\bm{x})}{(\bm{\alpha}_{l,j}!){\sum_{j'=1}^{N_l} {\omega_{l,j'}(\bm{x})} }}\left(\bm{x}^{\bm{\alpha}_{l,j}} -\sum^{l-1}_{k=0}{\sum^{Q_k}_{j'=1}{\sum_{i'=1}^{N_k}{a^*_{k,j',i'}(\bm{x})\delta_{k,i'}D_{k,j'}(\bm{x}^{ \bm{\alpha}_{l,j}})			
		}                }                } \right),
	\end{equation*}
	for all $1\le j\le Q_l$ and $1\le i\le N_l$.
\end{corollary}

\begin{proof}
	$m_l=0$ makes that $T_{l}=span\ \{\bm{x}^{\bm{\alpha}_{l,j}}| 1\leq j\leq Q_{l}\}$ and Theorem \ref{theorem:S-MH-k+1} remains valid. The solution $\bm{a}^*_{l}$ exists and is unique, and $\bm{a}^*_{l}=\tilde{\bm{W}}_{l}\bm{P}_{l}\left(\bm{P}_{l}^T\tilde{\bm{W}}_{l}\bm{P}_{l}\right)^{-1}\bm{R}_{p}(\bm{x})$. 
	In Remark \ref{Remk:MLS-QI} we explained that $\bm{a}^*_{l}$ obtained using different bases of $T_{l}$ is identical. Therefore, in this proof we choose the common power basis, which gives $\bm{p}_{l}(\bm{x})=(\bm{x}^{\bm{\alpha}_{l,1}},\cdots,\bm{x}^{\bm{\alpha}_{l,Q_l}})^\top$. In this case, the matrices $\bm{P}_{k,l}$ for all $0\le k\le l$ are sparse. The most important matrix $\bm{P}_{l}=\bm{P}_{l,l}$ is the most sparse. We let the first $N_l$ rows of $\bm{P}_{l}$ form the matrix $\tilde{\bm{P}}_1$, rows $N_l+1$ through $2N_l$ form $\tilde{\bm{P}}_2$, and similarly construct $\tilde{\bm{P}}_j$ for all $1\le j\le Q_l$. It is easy to verify that in $\tilde{\bm{P}}_j$ only the $j$-th column is non-zero, and this column consists entirely of the constant $\bm{\alpha}_{l,j}!$. If we denote $\bm{W}_{l}=diag\left({\omega_{l,1}(\bm{x})},\cdots,{\omega_{l,N_l}(\bm{x})}\right)$, then $\bm{P}_{l}$ and $\tilde{\bm{W}}_{l}$ can be expressed as
	\begin{align*}
		\bm{P}_{l}=\begin{pmatrix}
			\tilde{\bm{P}}_1\\
			\vdots\\
			\tilde{\bm{P}}_{Q_l}
		\end{pmatrix}
		\qquad\text{and}\qquad
		\tilde{\bm{W}}_{l}=\begin{pmatrix}
			\bm{W}_{l}& &\\
			&\ddots&\\
			& & \bm{W}_{l}
		\end{pmatrix}.
	\end{align*}
	Consequently we have
	\begin{align*}
		\tilde{\bm{W}}_{l}\bm{P}_{l}=\begin{pmatrix}
			\bm{W}_{l}\tilde{\bm{P}}_1\\
			\vdots\\
			\bm{W}_{l}\tilde{\bm{P}}_{Q_l}
		\end{pmatrix}
		\qquad\text{and}\qquad
		\bm{P}^{\top}_{l}\tilde{\bm{W}}_{l}\bm{P}_{l}=\sum_{j=1}^{Q_l} \tilde{\bm{P}}^{\top}_j \bm{W}_{l} \tilde{\bm{P}}_j.
	\end{align*}
	Because of the structure of $\tilde{\bm{P}}_j$, the matrix $\bm{W}_{l}\tilde{\bm{P}}_j$ also has only the $j$-th column non-zero. The $j$-th column is $\left(\bm{\alpha}_{l,j}!\omega_{l,1},\cdots,\bm{\alpha}_{l,j}!\omega_{l,N_l}\right)^{\top}$. Therefore, in $\tilde{\bm{P}}^{\top}_j \bm{W}_{l} \tilde{\bm{P}}_j$ only the $j$-th diagonal element
	is non-zero, which equals to $(\bm{\alpha}_{l,j}!)^2{\sum_{j=1}^{N_l} {\omega_{l,j}(\bm{x})} } > 0$. Clearly $\bm{P}^{\top}_{l}\tilde{\bm{W}}_{l}\bm{P}_{l}$ is a diagonal matrix with all diagonal elements positive. Its inverse can be computed as $$\left(\bm{P}_{l}^T\tilde{\bm{W}}_{l}\bm{P}_{l}\right)^{-1}=diag\left(\frac{1}{(\bm{\alpha}_{l,1}!)^2{\sum_{j=1}^{N_l} {\omega_{l,j}(\bm{x})} }},\cdots, \frac{1}{(\bm{\alpha}_{l,Q_l}!)^2{\sum_{j=1}^{N_l} {\omega_{l,j}(\bm{x})} }} \right).$$ Recalling the definition of $\bm{R}_{p}(\bm{x})$, we see that for all $1\le j\le Q_l$ and $1\le i\le N_l$,
	\begin{align*}
		a^*_{l,j,i}&=\bm{\alpha}_{l,j}!\omega_{l,i}(\bm{x}) \times \frac{1}{(\bm{\alpha}_{l,j}!)^2{\sum_{j'=1}^{N_l} {\omega_{l,j'}(\bm{x})} }} \times R^{l-1}_{\bm{x}}(\bm{x}^{\bm{\alpha}_{l,j}})\\
		&=\frac{\omega_{l,i}(\bm{x})}{(\bm{\alpha}_{l,j}!){\sum_{j'=1}^{N_l} {\omega_{l,j'}(\bm{x})} }}\left(\bm{x}^{\bm{\alpha}_{l,j}} -\sum^{l-1}_{k=0}\sum^{Q_k}_{j'=1}\sum_{i'=1}^{N_k}a^*_{k,j',i'}(\bm{x})\delta_{k,i'}D_{k,j'}(\bm{x}^{\bm{\alpha}_{l,j}}) \right) .
	\end{align*}
\end{proof}

Since we only modify the value of $\tilde{m}_{l}$, the results obtained in the previous section remain applicable. Using the solution from Corollary \ref{coro:S-MH-k+1} to update the shape functions $\bigcup^{l-1}_{k=0}\bigcup^{Q_k}_{j=1}\{a^*_{k,j,i}(\bm{x})\}_{i=1}^{N_{k}}$ yields a $(l,l)$-LPR $\bigcup^{l}_{k=0}\bigcup^{Q_k}_{j=1}\{a^*_{k,j,i}(\bm{x})\}_{i=1}^{N_{k}}$. 
It can be observed that this update involves no matrix inversion. It only requires computing the derivatives of each basis function in $T_{l}$, which can be done explicitly. Since the basis functions are all polynomials, these derivative computations are straightforward. Because this update process is essentially the same as the Shepard method, we refer to it as the \textbf{Shepard update}. Compared with the standard update, the Shepard update requires less computation.

As mentioned earlier, at Step $l$ only a $(l-1,l-1)$-LPR is needed to perform the update by solving problem (\ref{P-MH-MLS}). However, at Step $(l-1)$, we can  obtain a $(\tilde{m}_{l-1},l-1)$-LPR. Although the Shepard update can efficiently complete the update at Step $(l-1)$, it still requires the $(l-1)$-th order sampling data $F_{l-1}$ and $X_{l-1}$. Reviewing Definition \ref{def:(m,l)-LPR} of $(m,l)$-LPR reveals that, in fact, one can increase the parameter $l$ simply by adding zero functions. Specifically, at Step $l$, $s^{(l)}_f$ can be updated in the following way.
\begin{theorem}
	\label{theorem:Skipping update}
	Suppose $\bigcup^{l-1}_{k=0}\bigcup^{Q_k}_{j=1}\{a^*_{k,j,i}\}_{i=1}^{N_{k}}$ is a $(l',l-1)$-LPR for $X_0,\cdots,X_{l-1}$ and $l' \geq l-1$. Then for any point set $X_l$,  $\bigcup^{l}_{k=0}\bigcup^{Q_k}_{j=1}\{a^*_{k,j,i}\}_{i=1}^{N_{k}}$ is an $(l',l)$-LPR, where $a^*_{l,j,i}(\bm{x})=0$	for all $1 \leq j\leq Q_l$ and $1 \leq i\leq N_l$.	
\end{theorem}

The proof is omitted here since it suffices to verify the conditions in Definition \ref{def:(m,l)-LPR} sequentially. Theorem \ref{theorem:Skipping update} is applicable to any point set $X_l$, and since the added shape functions $\bigcup^{Q_l}_{j=1}\{a^*_{l,j,i}\}_{i=1}^{N_{l}}$ are all zero, in fact, the proposed method directly skips the $l$-th order sampling data. We therefore refer to this strategy as the \textbf{skipping update}. The ability to skip sampling data means that in practical computation, not always the sampling from $0$ to $L$ orders is required. If the $l$-th order sampling data are missing, using the skipping update at Step $l$ can ensures that the multilevel method remains effective. 

In addition, if $l'$ is sufficiently large in the $(l',l)$-LPR obtained at Step $l$, then the skipping update can be applied in multiple subsequent steps. Specifically, if a standard update with $m_l=1$ is employed at Step $l$, the following step can use the skipping update. If $m_l=2$, the next two steps can use the skipping update, and so on.

It can be found from the content in this section that the proposed MH-MLS exhibits extremely high flexibility. At each level of computation, one can not only set the corresponding approximation order through the standard update but also employ the Shepard update to reduce computation or the skipping update to skip the computation of that level entirely. For a specified $L$, the number of possible combinations of the three update strategies is enormous. 

To facilitate numerical experiments aimed at verifying the correctness of the theoretical results, we designate the case where the Shepard update is applied at all levels as the multilevel Hermite-Type Shepard (MH-Shepard), the case where the Shepard update is applied from Step $0$ to Step $L-1$ and the standard update is applied at the final step as the multilevel Hermite-Type Semi-Shepard (MH-Semi-Shepard), and the case where only the standard update and the skipping update are employed as the skipping-level Hermite-Type moving least squares (SH-MLS). These are all derived variants of MH-MLS. 

\begin{remark}
	\label{Remk:update}
	The Shepard update and skipping update imply that we can significantly reduce the computations or omit certain sampling information, and still achieve an approximation $s_f^{(L)}$ with a certain desired approximation order by carefully setting $m_0, m_1, \cdots, m_{L-1}$. However, the subsequent numerical experiments would demonstrate an intuitive result: under the same $m_{L}$, the standard update that requires more computations and data results in a smaller error. This means that users can combine Shepard update, skipping update and standard update to balance accuracy, computational cost, and cases where derivatives of certain orders are unavailable. This demonstrates the flexibility of our proposed multilevel method.
\end{remark}

Since the skipping update can be realized by skipping computation of the level, here we present the Shepard update at Step $l$ in Algorithm \ref{Alg:2}.
\begin{algorithm}
	\caption{Shepard Update at Step $l$}
	\raggedright
	\label{Alg:2}
	{\bf Input:} Sampling point sets $\{X_k\}^{l}_{k=0}$, multi-index set $A=\{\bm{\alpha}:|\bm{\alpha}|\le l-1\}$, $(l-1,l-1)$-LPR $\bigcup^{l-1}_{k=0}\bigcup^{Q_k}_{j=1}\{a^*_{k,j,i}(\bm{x})\}_{i=1}^{N_{k}}$, weight function $\phi_{l}$, support radius $r_{l}$, evaluation point $\bm{x}$;
	\begin{algorithmic}
		\STATE {Generate multi-index set $A'=\{\bm{\alpha}_{l,j}:1\le j\le Q_{l}\}$;}
		\STATE {Set $\bm{p}_{l}(\bm{x})=(\bm{x}^{\bm{\alpha}_{l,1}},\cdots,\bm{x}^{\bm{\alpha}_{l,Q_l}})^\top$;}
		\STATE {Compute matrices $\bm{P}_{0,l},\cdots,\bm{P}_{l-1,l}$ based on $A$, $A'$, and $\bm{p}_{l}(\bm{x})$;}
		\STATE {Compute $\omega_{l,1}(\bm{x}),\cdots,\omega_{l,N_{l}}(\bm{x})$ from $X_{l}$;}	
		\STATE {Set $\omega_s=\sum_{j=1}^{N_{l}}{\omega_{l,j}(\bm{x})}$;}
		\STATE {$\bm{R}=\bm{p}_{l}(\bm{x})-\sum_{k=0}^{l-1} {\bm{P}^{\top}_{k,l}  \bm{a}^*_{k} }$.}
		\FOR{$j=1,\cdots,Q_{l}$}
		\FOR{$i=1,\cdots,N_{l}$}
		\STATE{$a^*_{l,j,i}=\frac{\omega_{l,i}(\bm{x})}{(\bm{\alpha}_{l,j}!)\sum_{j'=1}^{N_l} {\omega_{l,j'}(\bm{x})} }\bm{R}(j)$}
		\ENDFOR
		\ENDFOR
	\end{algorithmic}
	{\bf Output:} $(l,l)$-LPR $\bigcup^{l}_{k=0}\bigcup^{Q_k}_{j=1}\{a^*_{k,j,i}(\bm{x})\}_{i=1}^{N_{k}}$, multi-index set $A\cup A'$;
\end{algorithm}

\section{Numerical experiments}
\label{sec:4}
In this paper, we construct a multilevel Hermite-type moving least squares method (MH-MLS) suitable for Hermite problems using a multilevel strategy and derive its theoretical error bound. Considering computational efficiency and the possibility of missing derivative sampling data, we present three specialized variants of MH-MLS guided by our theoretical results. These are the multilevel Shepard method (MH-Shepard), the multilevel Semi-Shepard method (MH-Semi-Shepard), and the skip-level Hermite-type moving least squares (SH-MLS). The theoretical results in this paper apply to all four methods. In this section, we demonstrate the correctness of the theory and their practical computational characteristics through numerical experiments.

Since the theoretical error order in this paper is independent of the choice of the weight function $\omega_{l,i}(\bm{x})$, for all $0 \le l \le L$, the $\phi_l$ used to generate $\omega_{l,i}(\bm{x})$ are all chosen as Wendland's $C^4$ compactly supported function, i.e., $\phi_l(r) = (1-r)_+^6 (35r^2 + 18r + 3)$.

In this section, we generate scattered data by sampling the classical Franke test function \cite{Franke1979} on $\mathbb{R}^2$, whose formula is
\begin{align*}
	f(x,y)=&
	\frac{3}{4}\exp(-{\frac{(9x-2)^2+(9y-2)^2}{4}})
	+\frac{3}{4}\exp({-\frac{(9x+1)^2}{49}-\frac{9y+1}{10}})\\
	&-\frac{1}{5}\exp({-(9x-4)^2-(9y-7)^2})
	+\frac{1}{2}\exp(-{\frac{(9x-7)^2+(9y-3)^2}{4}}).
\end{align*}
The sampling point sets for each order, $X_0,\cdots,X_L$, are Halton point sets \cite{Halton1960} within $[0, 1]^2$. Their fill distances can be approximately estimated as $h_k \approx N_k^{-1/2}$ \cite{Levin1998}. We set $N_0=\cdots=N_L:=N$, i.e., $X_0,\cdots,X_l$ contain the same number of points, but they are all distinct Halton point sets.

To ensure numerical stability, we use a shifted and scaled polynomial basis \cite{Mirzaei2011} for the standard update and the power basis for the Shepard update. Since the weight functions employed are compactly supported, we utilize the generalized Octree (G-Octree) proposed in \cite{Zheng2026} to accelerate neighbor search which can reduce the computational time without affecting the results.

All experiments in this section are carried out on our PC, the CPU is Intel(R) Core(TM) i7-12700K 3.60 GHz, and the programming software is Matlab R2024a.

\subsection{A comparison of the errors of MH-MLS and its three variants}
\label{sec:4.1}
In this experiment, we choose $L=2$ and compute $s^{(0)}(x,y)$, $s^{(1)}(x,y)$, and $s^{(2)}(x,y)$ for MH-MLS, MH-Shepard, MH-Semi-Shepard, and SH-MLS, respectively. In MH-MLS, we set $m_0=m_1=m_2=2$, which yields $\tilde{m}_0=2$, $\tilde{m}_1=3$, and $\tilde{m}_2=4$.    In MH-Semi-Shepard, $\tilde{m}_2=4$. In SH-MLS, $X_1$ is skipped, i.e., $s^{(1)}=s^{(0)}$.

For each $0\le l\le 2$, we measure the error of $s^{(l)}$ as the average error on a $101\times 101$ uniform grid of points in $[0,1]^2$, i.e.,
\begin{equation*}
	e_l(h)=\frac{\sum_{i=0}^{100}\sum_{j=0}^{100}|f(0.01*i,0.01*j)-s^{(l)}(0.01*i,0.01*j)|}{101*101}.
\end{equation*}
To compute the convergence order, we sequentially set $N=1000,\ 4000,\ 16000,\ 64000$. The convergence order of $s^{(l)}(x,y)$ is then given by
\begin{equation*}
	\log_2\left(\frac{e_l(h)}{e_l(h/2)} \right).
\end{equation*}

Under the above settings, the errors and convergence orders of the approximation functions at each level for MH-MLS, MH-Shepard, MH-Semi-Shepard, and SH-MLS are presented in Tables \ref{tab:4.1.1}-\ref{tab:4.1.3}. Since MH-Shepard and MH-Semi-Shepard differ only in $s^{(2)}$, their results are combined in Table \ref{tab:4.1.1}.

\begin{table}[htbp]
	\centering
	\caption{Under different sizes of sampling point sets, the error and convergence order of the approximation functions of MH-MLS at all levels}
		\begin{tabular}{llllllll}
			\hline
			\multicolumn{2}{l}{} & \multicolumn{6}{l}{MH-MLS}        \\           
			\cmidrule(r){3-8}   
			&\multicolumn{1}{l}{} & \multicolumn{2}{l}{$s_0$} & \multicolumn{2}{l}{$s_1$} & \multicolumn{2}{l}{$s_2$} \\
			\cmidrule(r){3-4} \cmidrule(r){5-6} \cmidrule(r){7-8} $N$ 
			&$h$& \multicolumn{1}{l}{$e_0$} & \multicolumn{1}{l}{Order} & \multicolumn{1}{l}{$e_1$} & \multicolumn{1}{l}{Order} & \multicolumn{1}{l}{$e_2$} & \multicolumn{1}{l}{Order}  \\
			\hline
			1000 &	0.03162&	2.67E-04&--&		1.39E-04&--&		1.58E-05& --\\	
			4000&	0.01581 &	3.03E-05&	3.14 &	9.40E-06&	3.89 &	4.23E-07&	5.23 \\
			16000&	0.00791& 	3.34E-06&	3.18 &	5.99E-07&	3.97 &	1.51E-08&	4.81 \\
			64000&	0.00395 &	4.04E-07&	3.04& 	3.89E-08&	3.95& 	3.88E-10&	5.28 \\
			\hline
		\end{tabular}%
	\label{tab:4.1.1}%
\end{table}

\begin{table}[htbp]
	\centering
	\caption{Under different sizes of sampling point sets, the errors and convergence orders of the approximation functions of MH-Shepard and MH-Semi-Shepard at all levels}
	\resizebox{\textwidth}{!}{
		\begin{tabular}{llllllllll}
			\hline
			\multicolumn{2}{l}{} & \multicolumn{6}{l}{MH-Shepard}  & \multicolumn{2}{l}{MH-Semi-Shepard}      \\           
			\cmidrule(r){3-8}   \cmidrule(r){9-10}
			&\multicolumn{1}{l}{} & \multicolumn{2}{l}{$s_0$} & \multicolumn{2}{l}{$s_1$} & \multicolumn{2}{l}{$s_2$} & \multicolumn{2}{l}{$s_2$}\\
			\cmidrule(r){3-4} \cmidrule(r){5-6} \cmidrule(r){7-8} \cmidrule(r){9-10} $N$ 
			&$h$& \multicolumn{1}{l}{$e_0$} & \multicolumn{1}{l}{Order} & \multicolumn{1}{l}{$e_1$} & \multicolumn{1}{l}{Order} & \multicolumn{1}{l}{$e_2$} & \multicolumn{1}{l}{Order} & \multicolumn{1}{l}{$e_2$} & \multicolumn{1}{l}{Order} \\
			\hline
			1000&	0.03162& 	5.27E-03&--&		2.29E-03&--&		1.53E-04&--&1.51E-04
			&	--
			\\	
			4000&	0.01581& 	2.16E-03&	1.28& 	5.79E-04&	1.98& 	1.62E-05&	3.24&4.00E-06 &	5.24 
			\\
			16000&	0.00791& 	9.41E-04&	1.20& 	1.44E-04&	2.00 &	2.10E-06&	2.95&8.30E-08&	5.59 
			\\
			64000&	0.00395& 	4.67E-04&	1.01 &	3.69E-05&	1.97 &	2.41E-07&	3.12&1.85E-09&	5.49 
			\\
			\hline
		\end{tabular}%
	}
	\label{tab:4.1.2}%
\end{table}

\begin{table}[htbp]
	\centering
	\caption{Under different sizes of sampling point sets, the error and convergence order of the approximation functions of SH-MLS at all levels}
		\begin{tabular}{llllll}
			\hline
			\multicolumn{2}{l}{} & \multicolumn{4}{l}{SH-MLS}        \\           
			\cmidrule(r){3-6}   
			&\multicolumn{1}{l}{} & \multicolumn{2}{l}{$s_0=s_1$}  & \multicolumn{2}{l}{$s_2$} \\
			\cmidrule(r){3-4} \cmidrule(r){5-6}  $N$ 
			&$h$& \multicolumn{1}{l}{$e_0=e_1$} & \multicolumn{1}{l}{Order} &  \multicolumn{1}{l}{$e_2$} & \multicolumn{1}{l}{Order}  \\
			\hline
			1000&	0.03162  & 2.67E-04 &	--&		1.68E-05 &	--\\
			4000  & 0.01581  & 3.03E-05 & 3.14  & 4.65E-07 & 5.17  \\
			16000 & 0.00791  & 3.34E-06 & 3.18   & 1.67E-08 & 4.80  \\
			64000 & 0.00395  & 4.04E-07 & 3.04   & 4.25E-10 & 5.30  \\
			\hline
		\end{tabular}
	\label{tab:4.1.3}
\end{table}

According to Corollary \ref{corol:MH-MLS} and our settings, the theoretical approximation orders of MH-MLS for $s^{(0)}$, $s^{(1)}$, and $s^{(2)}$ should be 3, 4, and 5, respectively, which agree with the observed results in Table \ref{tab:4.1.1}. Since the Shepard update corresponds to choosing $m_k=0$ at the current level, it follows readily that the theoretical approximation orders of MH-Shepard for $s^{(0)}$, $s^{(1)}$, and $s^{(2)}$ should be 1, 2, and 3, respectively. Due to the standard update used in the final level, the theoretical approximation order of $s^{(2)}$ for MH-Semi-Shepard is 5. These are in accordance with the results observed in Table \ref{tab:4.1.2}. For SH-MLS, because $m_0=2$, theoretically both Step $1$ and Step $2$ can be skipped. We only skip Step $1$, yet the theoretical analysis for $s^{(0)}$ and $s^{(2)}$ remains applicable, with theoretical approximation orders of 3 and 5, respectively, which are in accordance with the results observed in Table \ref{tab:4.1.3}. The above results demonstrate that the multilevel method proposed in this paper for successively adding derivative sampling data of various orders is not only theoretically viable, but also yields practical results that in accordance with theoretical analysis. Moreover, the theoretical results for MH-MLS are applicable to its three variants as well.

It is worth noting that the observed convergence order for $s^{(2)}$ is 5 for MH-MLS, MH-Semi-Shepard, and SH-MLS, yet their corresponding errors differ. The approximation error obtained by MH-MLS is the smallest, that of MH-Semi-Shepard is the largest, and that of SH-MLS is slightly larger than that of MH-MLS. Such results are readily predictable: MH-MLS performs three standard updates and thus incurs the highest computational cost, while the Shepard update in MH-Semi-Shepard is explicit, making its computational cost the smallest. Although SH-MLS performs only two standard updates, its computational cost is higher than that of MH-Semi-Shepard, which would be demonstrated in the next experiment.

These observations indicate that the settings of $m$ in the first two steps of MH-MLS are ``redundant'' in theory, but this extra computation may help achieve lower errors. They also demonstrate that by adjusting different combinations of the standard update, Shepard update, and skipping update, one can obtain an MH-MLS approximation with specified convergence order but different approximation effects, which shows the remarkable flexibility of the proposed method.

\subsection{A comparison of the computational time of MH-MLS and its three variants}
\label{sec:4.2}
The previous experiment demonstrates the approximation errors of $s^{(0)}$, $s^{(1)}$, and $s^{(2)}$ for MH-MLS, MH-Semi-Shepard, and SH-MLS. In this experiment, under the same settings in Section \ref{sec:4.1}, we display the computational time required for each step, thereby demonstrating the computational efficiency of the various methods and their updating strategies.

For any $0\le l\le 2$, we denote the average computational time required for Step $l$ by $t_l$, which is the average time for evaluating $s^{(l)}$ at $101\times 101$ uniform grid points in $[0,1]^2$. In addition to the time per step, we use $T$ to represent the total average time for a single approximation. The average computational times and the average total times for MH-MLS, MH-Shepard, MH-Semi-Shepard, and SH-MLS are presented in Tables \ref{tab:4.2.1}-\ref{tab:4.2.3}, respectively. Since MH-Shepard and MH-Semi-Shepard differ only in their final step, their results are combined in Table \ref{tab:4.2.1}.

\begin{table}[htbp]
	\centering
	\caption{Under different sizes of sampling point sets, the average computational time and the average total time of MH-MLS at all levels}
		\begin{tabular}{llllll}
			\hline
			\multicolumn{2}{l}{} & \multicolumn{4}{l}{MH-MLS}        \\           
			\cmidrule(r){3-6}  $N$ 
			&$h$& \multicolumn{1}{l}{$t_0$} & \multicolumn{1}{l}{$t_1$}  & \multicolumn{1}{l}{$t_2$} & \multicolumn{1}{l}{$T$}  \\
			\hline
			1000  & 0.03162  & 9.76E-04 & 1.95E-03 & 1.29E-03 & 4.22E-03 \\
			4000  & 0.01581  & 1.06E-03 & 2.09E-03 & 1.40E-03 & 4.56E-03 \\
			16000 & 0.00791  & 1.13E-03 & 2.18E-03 & 1.46E-03 & 4.77E-03 \\
			64000 & 0.00395  & 1.25E-03 & 2.25E-03 & 1.61E-03 & 5.10E-03 \\
			\hline
		\end{tabular}%
	\label{tab:4.2.1}%
\end{table}

\begin{table}[htbp]
	\centering
	\caption{Under different sizes of sampling point sets, the average computational time and the average total time of MH-Shepard and MH-Semi-Shepard at all levels}
	\resizebox{\textwidth}{!}{
		\begin{tabular}{llllllll}
			\hline
			\multicolumn{2}{l}{} & \multicolumn{4}{l}{MH-Shepard}   & \multicolumn{2}{l}{MH-Semi-Shepard}     \\           
			\cmidrule(r){3-6} \cmidrule(r){7-8} $N$ 
			&$h$& \multicolumn{1}{l}{$t_0$} & \multicolumn{1}{l}{$t_1$}  & \multicolumn{1}{l}{$t_2$} & \multicolumn{1}{l}{$T$} & \multicolumn{1}{l}{$t_2$} & \multicolumn{1}{l}{$T$} \\
			\hline
			1000  & 0.03162  & 3.16E-05 & 3.71E-05 & 4.09E-05 & 1.10E-04 & 1.47E-04 & 2.16E-04 \\
			4000  & 0.01581  & 4.24E-05 & 4.39E-05 & 4.81E-05 & 1.34E-04 & 2.00E-04 & 2.86E-04 \\
			16000 & 0.00791  & 6.95E-05 & 5.78E-05 & 6.19E-05 & 1.89E-04 & 2.27E-04 & 3.54E-04 \\
			64000 & 0.00395  & 1.49E-04 & 9.34E-05 & 1.53E-04 & 3.96E-04 & 5.09E-04 & 7.51E-04 \\
			\hline
		\end{tabular}%
	}
	\label{tab:4.2.2}%
\end{table}

\begin{table}[htbp]
	\centering
	\caption{Under different sizes of sampling point sets, the average computational time and the average total time of SH-MLS at all levels}
		\begin{tabular}{llllll}
			\hline
			\multicolumn{2}{l}{} & \multicolumn{4}{l}{SH-MLS}        \\           
			\cmidrule(r){3-6}  $N$ 
			&$h$& \multicolumn{1}{l}{$t_0$} & \multicolumn{1}{l}{$t_1$}  & \multicolumn{1}{l}{$t_2$} & \multicolumn{1}{l}{$T$}  \\
			\hline
			1000  & 0.03162  & 9.68E-04 & 0.00E+00 & 1.29E-03 & 2.26E-03 \\
			4000  & 0.01581  & 1.09E-03 & 0.00E+00 & 1.43E-03 & 2.52E-03 \\
			16000 & 0.00791  & 1.14E-03 & 0.00E+00 & 1.48E-03 & 2.62E-03 \\
			64000 & 0.00395  & 1.26E-03 & 0.00E+00 & 1.63E-03 & 2.89E-03 \\
			\hline
		\end{tabular}%
	\label{tab:4.2.3}
\end{table}

Tables \ref{tab:4.2.1}-\ref{tab:4.2.3} show that average computational time $t_l$ increases with data size $N$ and level $l$. However, thanks to the use of compactly supported weight functions and the acceleration method based on G-Octree, the per-level computational time for a single approximation of the four methods remains very low. The $t_l$ for standard updates is on the order of $10^{-3}$ or $10^{-4}$, whereas the $t_l$ for Shepard updates is on the order of $10^{-4}$ or $10^{-5}$. In terms of the total computational time $T$, MH-MLS requires approximately 12 to 40 times the time of MH-Shepard, 6 to 20 times that of MH-Semi-Shepard, and twice that of SH-MLS. Combined with the approximation errors and convergence orders from the previous section, we observe that MH-Semi-Shepard can significantly reduce computational time while maintaining the same convergence order, while SH-MLS can achieve errors close to those of MH-MLS in about half the time.

These two numerical experiments show that the computational performance of the proposed MH-MLS is consistent with the theoretical analysis and that its structure is highly flexible. Users can freely arrange and combine standard updates, Shepard updates, and skipping updates to adjust approximation accuracy, reduce computational cost, or omit certain derivative data. Therefore, we believe that the proposed method not only has theoretical basis but also demonstrates excellent applicability.

\subsection{Performance of MH-MLS in other dimensions and under different settings}
\label{sec:4.3}
In the theoretical analysis, there are only few assumptions on the dimension of the data, $d$, the degrees of the polynomial spaces $m_0,\cdots,m_L$ and the domain of the function, $\Omega$. In this experiment, we select the function $g_d$ defined on the $d$-dimensional unit ball as the sampling function, whose formula is
\begin{equation*}
	g_d(\bm{x})=\exp\left(\sum_{i=1}^{d} {x_i}\right),
\end{equation*}
Let $X_0,\cdots,X_L$ be sets of points uniformly sampled within the $d$-dimensional unit ball. Their fill distances can be approximately estimated as $h_k \approx \left(V_d/N_k\right)^{1/d}$, where $V_d$ is the volume of the $d$-dimensional unit ball. As in the previous experiments, let $N_0 = \dots = N_L := N$, but they are distinct point sets. 
In this experiment, the average error at 1000 random points within the $d$-dimensional unit ball is used as the error of $s^{(l)}$, which introduces a certain degree of randomness compared to the previous experiment. For $d=3$, we set $N=1000,\ 8000,\ 64000$, and for $d=4$, $N=1000,\ 16000,\ 256000$.

In the previous experiments, we demonstrate the performance of MH-Shepard, MH-Semi-Shepard, and SH-MLS, all of which are variants derived from MH-MLS. To avoid an excessive number of tables, only the results of MH-MLS under two different sets of $m_0, \cdots, m_L$ for $d=3$ and $4$ are presented in this experiment. With $L=2$ and $m_0=m_1=m_2=2$, the approximation results of MH-MLS for $g_d$ with $d=3,\ 4$ are presented in Table \ref{tab:4.3.1}. With $L=2$ and $m_0=1,\ m_1=2,\ m_2=3$, the approximation results of MH-MLS for $g_d$ with $d=3,\ 4$ are presented in Table \ref{tab:4.3.2}.

\begin{table}[htbp]
	\centering
	\caption{Under different sizes of sampling point sets within the $3$- and $4$-dimensional unit balls, the error and convergence order of the approximation functions of MH-MLS with $m_0=2,\ m_1=2,\ m_2=2$}
		\begin{tabular}{llllllll}
			\hline
			\multicolumn{2}{l}{}  & \multicolumn{6}{l}{MH-MLS}        \\           
			\cmidrule(r){3-8}   
			\multicolumn{1}{l}{$d=3$}	&\multicolumn{1}{l}{} & \multicolumn{2}{l}{$s_0$} & \multicolumn{2}{l}{$s_1$} & \multicolumn{2}{l}{$s_2$} \\
			\cmidrule(r){3-4} \cmidrule(r){5-6} \cmidrule(r){7-8} $N$ 
			&$h$& \multicolumn{1}{l}{$e_0$} & \multicolumn{1}{l}{Order} & \multicolumn{1}{l}{$e_1$} & \multicolumn{1}{l}{Order} & \multicolumn{1}{l}{$e_2$} & \multicolumn{1}{l}{Order}  \\
			\hline
			1000  & 0.16120  & 1.98E-03 & --     & 3.20E-04 & --     & 2.13E-05 & -- \\
			8000  & 0.08060  & 2.11E-04 & 3.23  & 2.59E-05 & 3.63  & 5.61E-07 & 5.25  \\
			64000 & 0.04030  & 2.28E-05 & 3.21  & 1.86E-06 & 3.80  & 1.75E-08 & 5.01  \\
			\hline
			\multicolumn{2}{l}{}  & \multicolumn{6}{l}{MH-MLS}        \\           
			\cmidrule(r){3-8}   
			\multicolumn{1}{l}{$d=4$}	&\multicolumn{1}{l}{} & \multicolumn{2}{l}{$s_0$} & \multicolumn{2}{l}{$s_1$} & \multicolumn{2}{l}{$s_2$} \\
			\cmidrule(r){3-4} \cmidrule(r){5-6} \cmidrule(r){7-8} $N$ 
			&$h$& \multicolumn{1}{l}{$e_0$} & \multicolumn{1}{l}{Order} & \multicolumn{1}{l}{$e_1$} & \multicolumn{1}{l}{Order} & \multicolumn{1}{l}{$e_2$} & \multicolumn{1}{l}{Order}  \\
			\hline
			1000  & 0.26504  & 1.12E-02 & --     & 2.00E-03 & --     & 3.14E-04 & -- \\
			16000 & 0.13252  & 1.53E-03 & 2.87  & 1.51E-04 & 3.73  & 1.36E-05 & 4.52  \\
			256000 & 0.06626  & 1.66E-04 & 3.20  & 8.27E-06 & 4.19  & 4.27E-07 & 5.00  \\
			\hline
		\end{tabular}%
	\label{tab:4.3.1}%
\end{table}

\begin{table}[htbp]
	\centering
	\caption{Under different sizes of sampling point sets within the $3$- and $4$-dimensional unit balls, the error and convergence order of the approximation functions of MH-MLS with $m_0=1,\ m_1=2,\ m_2=3$}
		\begin{tabular}{llllllll}
			\hline
			\multicolumn{2}{l}{}  & \multicolumn{6}{l}{MH-MLS}        \\           
			\cmidrule(r){3-8}   
			\multicolumn{1}{l}{$d=3$}	&\multicolumn{1}{l}{} & \multicolumn{2}{l}{$s_0$} & \multicolumn{2}{l}{$s_1$} & \multicolumn{2}{l}{$s_2$} \\
			\cmidrule(r){3-4} \cmidrule(r){5-6} \cmidrule(r){7-8} $N$ 
			&$h$& \multicolumn{1}{l}{$e_0$} & \multicolumn{1}{l}{Order} & \multicolumn{1}{l}{$e_1$} & \multicolumn{1}{l}{Order} & \multicolumn{1}{l}{$e_2$} & \multicolumn{1}{l}{Order}  \\
			\hline
			1000  & 0.16120  & 5.51E-02 & --     & 1.35E-03 & --     & 2.02E-05 & -- \\
			8000  & 0.08060  & 1.48E-02 & 1.90  & 9.12E-05 & 3.89  & 4.17E-07 & 5.60  \\
			64000 & 0.04030  & 3.49E-03 & 2.08  & 5.13E-06 & 4.15  & 7.06E-09 & 5.88  \\
			\hline
			\multicolumn{2}{l}{}  & \multicolumn{6}{l}{MH-MLS}        \\           
			\cmidrule(r){3-8}   
			\multicolumn{1}{l}{$d=4$}	&\multicolumn{1}{l}{} & \multicolumn{2}{l}{$s_0$} & \multicolumn{2}{l}{$s_1$} & \multicolumn{2}{l}{$s_2$} \\
			\cmidrule(r){3-4} \cmidrule(r){5-6} \cmidrule(r){7-8} $N$ 
			&$h$& \multicolumn{1}{l}{$e_0$} & \multicolumn{1}{l}{Order} & \multicolumn{1}{l}{$e_1$} & \multicolumn{1}{l}{Order} & \multicolumn{1}{l}{$e_2$} & \multicolumn{1}{l}{Order}  \\
			\hline
			1000  & 0.26504  & 1.16E-01 & --     & 6.12E-03 & --     & 2.32E-04 & -- \\
			16000 & 0.13252  & 3.17E-02 & 1.87  & 4.92E-04 & 3.64  & 4.97E-06 & 5.54  \\
			256000 & 0.06626  & 6.95E-03 & 2.19  & 2.61E-05 & 4.23  & 1.01E-07 & 5.62  \\
			\hline
		\end{tabular}%
	\label{tab:4.3.2}%
\end{table}

When $m_0=2,\ m_1=2,\ m_2=2$, the theoretical convergence orders should be 3, 4, and 5, respectively. Due to the use of random points, although the results in Table \ref{tab:4.3.1} show some slight deviation from the theoretical values, we still consider them to be consistent with our theoretical results. These results provide additional numerical evidence of the performance of the proposed method on non-square domains and in dimensions higher than two. When $m_0=1,\ m_1=2,\ m_2=3$, the theoretical convergence orders should be 2, 4, and 6 which are close to the results in Table \ref{tab:4.3.2}. This demonstrates the high flexibility in setting the degrees, $m_0,\cdots, m_L$, of polynomial spaces at each level. When sufficient data is available, they can be set to sufficiently large values to achieve a faster convergence order. However, it is worth noting that when $m_2=3$, the computation involves a polynomial space of degree 5. In this case, the observed results show a relatively large deviation from the theory, which may be attributed to the Runge phenomenon. Therefore, it is generally not recommended to use excessively large $m$.

The results in this section demonstrate that MH-MLS is capable of approximating not only functions like the Franke test function defined on the 2-dimensional unit square but also functions in other dimensions and on other domains. In fact, the theoretical analysis imposes no restrictions on the dimension $d$. Furthermore, the settings of $m_0,\cdots, m_L$ exhibit considerable flexibility. Based on these results, we believe the proposed method is applicable to a wide variety of problems.

\section{Conclusion}
\label{Conclusion}

Since the classical Hermite-type moving least squares method lacks sufficient theoretical analysis, this paper introduces a multilevel framework and proposes a multilevel Hermite-type moving least squares method. By defining a specialized local polynomial reproduction, we derive error bounds for the approximations obtained at each level. Based on these theoretical results, we propose a Shepard update that reduces computational cost and a skipping update that can skip sampling data of a certain order. Through various combinations of the standard update, Shepard update, and skipping update, we present three derived variants of the proposed method.

Numerical experiments demonstrate that convergence orders observed at each level for the proposed method and its variants agree with theoretical error orders, confirming the theory. Meanwhile, the experiments show that the Shepard update effectively reduces computational time at each level, and the skipping update can completely omit sampling data of a certain order while preserving the effectiveness of the multilevel method. Users can flexibly combine these update strategies as needed to obtain approximations with theoretical guarantees, demonstrating the excellent applicability of the proposed method.

From a theoretical perspective, the proposed method and theoretical results may facilitate error estimation for the classical Hermite-type moving least squares method. Moreover, the theoretical details of a multilevel Hermite-type generalized moving least squares, which can approximate the specified derivative function using data with high-order sampling, can be considered based on the theoretical approach presented in this paper.

\appendix
\section{Proof of Theorem \ref{theorem:(m,l)-LPR}}
\label{ap:A}
\begin{proof}
	Let $p\in \mathbb{P}^d_m$ be an arbitrary polynomial. Then by property (1) of Definition \ref{def:(m,l)-LPR}, for any $\bm{x}\in\Omega$ we have
	\begin{align*}
		|f(\bm{x})-s(\bm{x})| &\leq |f(\bm{x})-p(\bm{x})|+|p(\bm{x})-s(\bm{x})|\\
		&\leq |f(\bm{x})-p(\bm{x})|+\sum_{k=0}^l\sum_{j=1}^{Q_k}\sum_{i=1}^{N_k}|u_{k,j,i}(\bm{x})|\,|D_{k,j}p(\bm{x}_{k,i})-D_{k,j}f(\bm{x}_{k,i})|.
	\end{align*}
	Let $B:=B(\bm{x},R_l)$ where $R_l=\max_{0\le k\le l} C_{k,2}h_k$. By property (3) in Definition \ref{def:(m,l)-LPR}, if $\bm{x}_{k,i}\notin B$ then $u_{k,j,i}(\bm{x})=0$ for all $1\leq j\leq Q_k$. Therefore, defining $I_k(\bm{x}):=\{i\in\{1,\cdots,N_k\}:\bm{x}_{k,i}\in B\}$, the above inequality becomes
	\begin{align*}
		|f(\bm{x})-s(\bm{x})| &\leq |f(\bm{x})-p(\bm{x})|+\sum_{k=0}^l\sum_{j=1}^{Q_k}\sum_{i\in I_k(\bm{x})}|u_{k,j,i}(\bm{x})|\,|D_{k,j}p(\bm{x}_{k,i})-D_{k,j}f(\bm{x}_{k,i})|\\
		&\leq \|f-p\|_{L_\infty(B)}+\sum_{k=0}^l\sum_{j=1}^{Q_k}\sum_{i\in I_k(\bm{x})}|u_{k,j,i}(\bm{x})|\,\|D^{\bm{\alpha}_{k,j}}p-D^{\bm{\alpha}_{k,j}}f\|_{L_\infty(B)}.
	\end{align*}
	
	Since $f\in C^{m+1}(\Omega^*)$, its Taylor expansion about $\bm{x}$ exists. For any $\bm{y}\in\Omega$ and $|\bm{\beta}|=m+1$, there exists $\bm{\xi}(\bm{y},\bm{\beta})\in\Omega^*$ such that
	\begin{equation*}
		f(\bm{y})=\sum_{|\bm{\beta}|\leq m}\frac{D^{\bm{\beta}}f(\bm{x})}{\bm{\beta}!}(\bm{y}-\bm{x})^{\bm{\beta}}+\sum_{|\bm{\beta}|=m+1}\frac{D^{\bm{\beta}}f(\bm{\xi}(\bm{y},\bm{\beta}))}{\bm{\beta}!}(\bm{y}-\bm{x})^{\bm{\beta}}.
	\end{equation*}
	Clearly, the first summand is a $d$-variate polynomial of degree at most $m$. In the preceding analysis $p$ is an arbitrary polynomial in $\mathbb{P}^d_m$, so we can choose $p(\bm{y})=\sum_{|\bm{\beta}|\leq m}\frac{D^{\bm{\beta}}f(\bm{x})}{\bm{\beta}!}(\bm{y}-\bm{x})^{\bm{\beta}}$, and the previous estimate remains valid.
	
	Referring to the proof of Theorem 4.3 in \cite{Mirzaei2011}, we can find that for any multi-index $\bm{\alpha}$ with $|\bm{\alpha}|\leq m$,
	$$\|D^{\bm{\alpha}}p-D^{\bm{\alpha}}f\|_{L_\infty(B)}\leq\left(C_{M,2}h_M\right)^{m+1-|\bm{\alpha}|}|f|_{C^{m+1}(\Omega^*)}.$$
	
	Consequently,
	\begin{align*}
		|f(\bm{x})-s(\bm{x})| 
		&\leq \left(C_{M,2}h_M\right)^{m+1}|f|_{C^{m+1}(\Omega^*)} \\
		&\quad + \sum_{k=0}^l\left(\left(C_{M,2}h_M\right)^{m+1-k}|f|_{C^{m+1}(\Omega^*)}\left(\sum_{j=1}^{Q_k}\sum_{i\in I_k(\bm{x})}|u_{k,j,i}(\bm{x})|\right)\right).
	\end{align*}	
	Then by property (2) in Definition \ref{def:(m,l)-LPR}, we can obtain
	\begin{align*}
		|f(\bm{x})-s(\bm{x})| &\leq \left(C_{M,2}h_M\right)^{m+1}|f|_{C^{m+1}(\Omega^*)}+\left(\sum_{k=0}^l C_{k,1}C_{M,2}^{\,m+1-k}\right)h_M^{m+1}|f|_{C^{m+1}(\Omega^*)}.
	\end{align*}
	Thus, taking $C=C_{M,2}^{\,m+1}+\sum_{k=0}^l C_{k,1}C_{M,2}^{\,m+1-k}$ completes the proof.
\end{proof}

\section{Verification of the containment relationship $B_1 \subset C(\bm{x}) \subset C(\bm{x})^* \subset B_2$}
\label{ap:B}

We first recall two geometric results from Wendland~\cite[Lemmas 3.7 and 3.12]{Wendland2004}, which would be used to establish the required ball inclusions.

\begin{lemma}
	\label{lemma:B1}
	Let $C=C(\bm{x},\bm{\xi},\theta,r)$ be a cone defined by $$C(\bm{x},\bm{\xi},\theta,r)=\left\{\bm{x}+\lambda\bm{y}:\|\bm{y}\|_2=1,\ \bm{y}^T\bm{\xi}\geq\cos\theta,\ 0\leq\lambda\leq r\right\}.$$ For every $h\leq r/(1+\sin\theta)$, the closed ball $B(\bm{y}_0,h\sin\theta)$, with $\bm{y}_0=\bm{x}+h\bm{\xi}$, is contained in $C$.
\end{lemma}

\begin{lemma}
	\label{lemma:B2}
	Let $C=C(\bm{x},\bm{\xi},\theta,r)$ with angle $\theta \in (0,\pi/5]$ and radius $r>0$.
	Define
	$$
	\bm{z}=
	\bm{x}+\frac{r}{1+\sin\theta}\bm{\xi}.
	$$
	Then, for every $\bm{y}\in C$,
	$$
	\|\bm{y}-\bm{z}\|_2
	\leq\frac{r}{1+\sin\theta}.
	$$
\end{lemma}

Here we have omitted their proofs. 
We now verify the containment relationship $B_1 \subset C(\bm{x}) \subset C(\bm{x})^* \subset B_2$.
Recall that
$$
R=C_{\theta,m_l}h_l,\qquad
\bm{c}=\bm{x}
+\frac{R}{1+\sin\theta}\bm{\xi},
$$
and
$$
\rho_1=\frac{R\sin\theta}{1+\sin\theta},
\qquad
\rho_2=R+R_{l-1}.
$$

First, applying Lemma \ref{lemma:B1} with
$r=R$ and $h=R/(1+\sin\theta)$ gives
$$
B(\bm{c},\rho_1)\subset C(\bm{x}),
$$
that is,
$$
B_1\subset C(\bm{x}).
$$

Next, by Lemma \ref{lemma:B2}, we have
$$
\|\bm{y}-\bm{c}\|_2
\leq\frac{R}{1+\sin\theta}
\leq R,
\qquad
\forall\,\bm{y}\in C(\bm{x}).
$$
Consequently,
$$
C(\bm{x})\subset B(\bm{c},R).
$$

By the definition
$$
C(\bm{x})^*
=
\bigcup_{\bm{y}\in C(\bm{x})}
B(\bm{y},R_{l-1}),
$$
we immediately obtain
$$
C(\bm{x})\subset C(\bm{x})^*.
$$
Furthermore, for any $\bm{z}\in C(\bm{x})^*$,
there exists $\bm{y}\in C(\bm{x})$ such that
$$
\|\bm{z}-\bm{y}\|_2\leq R_{l-1}.
$$
Using the triangle inequality, we obtain
$$
\begin{aligned}
	\|\bm{z}-\bm{c}\|_2
	&\leq
	\|\bm{z}-\bm{y}\|_2
	+\|\bm{y}-\bm{c}\|_2\\
	&\leq R_{l-1}+R=\rho_2.
\end{aligned}
$$
Hence,
$$
C(\bm{x})^*\subset B(\bm{c},\rho_2)=B_2.
$$

Combining the above results, we conclude that
$$	B_1\subset C(\bm{x})
	\subset C(\bm{x})^*
	\subset B_2,
$$
which completes the verification.

\section{Polynomial growth inequality on concentric balls}
\label{ap:C}
\begin{lemma}[Polynomial growth inequality on balls]
	\label{lemma:polynomial-ball-growth}
	Assume that $B_1$ and $B_2$ are two balls of radius $\rho_1$ and $\rho_2$, respectively, and $B_1\subset B_2\subset \mathbb{R}^d$. Then, for any $p\in\mathbb{P}_m^d$,
	\begin{equation}
		\label{equ:polynomial-ball-growth}
		\|p\|_{L^\infty(B_2)}
		\leq
		\left(\frac{2\rho_2}{\rho_1}\right)^m
		\|p\|_{L^\infty(B_1)}.
	\end{equation}
\end{lemma}

This lemma is widely applied in the analysis of multivariate polynomials. The proof is omitted here. Interested readers can refer to Lemma B.1 in \cite{Melenk2005}.

\bibliographystyle{amsplain}
\bibliography{MyBib}

\end{document}